\documentclass[final,3p,times]{elsarticle}
\usepackage[T1]{fontenc}
\usepackage{amsmath,amssymb,amsthm,mathtools}
\usepackage{array,booktabs,longtable,float,enumitem,microtype,xcolor}
\usepackage[
  breaklinks,
  colorlinks=true,
  linkcolor=blue,
  citecolor=blue,
  urlcolor=blue,
  pdfauthor={Zhiqi Chen, Zhen Zheng, and Yiyi Zhu},
  pdftitle={Post-Lie Structures on the Complex Four-Dimensional Oscillator Lie Algebra}
]{hyperref}
\numberwithin{equation}{section}
\theoremstyle{plain}
\newtheorem{lemma}{Lemma}[section]
\newtheorem{theorem}[lemma]{Theorem}

\newtheorem{proposition}[lemma]{Proposition}
\theoremstyle{definition}
\newtheorem{definition}[lemma]{Definition}

\newtheorem{example}[lemma]{Example}
\theoremstyle{remark}
\newtheorem{remark}[lemma]{Remark}
\newcommand{\C}{\mathbb C}

\newcommand{\g}{\mathfrak d_4}
\newcommand{\Der}{\operatorname{Der}}
\newcommand{\Aut}{\operatorname{Aut}}
\newcommand{\Span}{\operatorname{span}}
\newcommand{\br}[2]{[#1,#2]}

\allowdisplaybreaks
\journal{}
\biboptions{sort&compress}
\begin{document}

\begin{frontmatter}
\title{Post-Lie Structures on the Complex Four-Dimensional Oscillator Lie Algebra}
\author[1]{{Zhiqi} {Chen}}
\author[1]{{Zhen} {Zheng}}
\author[1]{{Yiyi} {Zhu}\corref{cor1}}
\cortext[cor1]{Corresponding author}
\ead{yzhu51@gdut.edu.cn}
\affiliation[1]{
  organization={School of Mathematics and Statistics, Guangdong University of Technology},
  city={Guangzhou},
  postcode={510520},
  country={China}
}\begin{abstract}
Up to automorphisms, we classify post-Lie algebra structures on the complex four-dimensional oscillator Lie algebra, which is solvable Lie algebras carrying bi-invariant Lorentzian metrics. We determine its derivation algebra and automorphism group, express the post-Lie identities as thirty polynomial equations in twenty coefficients. The classification is organized by the left multiplication associated with a generator of the centre. When this operator is nonzero, the identities force it to be either semisimple or nilpotent of square zero, and we obtain an irredundant list of normal forms. When it vanishes, we stratify the solution set by the diagonal parts of the left multiplications associated with the two noncentral generators of the derived ideal. The strata with one or two nonzero diagonal columns admit unique normal forms. For the remaining stratum, we describe the isomorphism classes by explicit torus actions on quotient vector spaces, together with the identifications induced by the second component of the automorphism group. These results give a complete description of the isomorphism classes without imposing an additional ansatz on the product.

\end{abstract}
\end{frontmatter}

\section{Introduction}\label{sec:introduction}
Post-Lie algebras provide a common algebraic language for problems arising
in operad theory, differential geometry, and integrable systems. They were
introduced by Vallette in the study of generalized partition posets and
Koszul operads \cite{Vallette2007}. Bai, Guo, and Ni developed their relation
to nonabelian generalized Lax pairs, extended $\mathcal O$-operators, and
Yang--Baxter equations \cite{BaiGuoNi2010}. Munthe-Kaas and Lundervold showed
that post-Lie algebras underlie Lie--Butcher series and arise from geometric
constructions on homogeneous spaces \cite{MuntheKaasLundervold2013}.
The formulation in terms of pairs of Lie algebras was developed by Burde,
Dekimpe, and Vercammen in connection with affine actions on Lie groups,
in particular NIL-affine actions \cite{BurdeDekimpeVercammen2012}.

A post-Lie product on a fixed Lie algebra determines a second Lie bracket
on the same vector space. Its classification therefore involves both the
compatibility of these two brackets and the automorphisms of the fixed
algebra. General existence and nonexistence results describe how the
semisimple, solvable, nilpotent, or perfect nature of the two Lie algebras
restricts such products
\cite{BurdeDekimpe2013,BurdeDekimpe2016,BurdeEnderMoens2018,BurdeDekimpeMonadjem2024}.
These structural results motivate explicit classification problems in low
dimensions. When the fixed bracket is zero, the post-Lie identities reduce
to the pre-Lie identities; the three-dimensional complex case is covered
by Bai's classification of left-symmetric algebras \cite{Bai2009}.
Classifications for nonabelian fixed Lie algebras include
$\mathfrak{sl}(2,\mathbb C)$ \cite{PanLiuBaiGuo2012},
$\mathfrak{gl}(2,\mathbb C)$ \cite{ShengTang2013}, and the solvable algebra
$\mathfrak t(2,\mathbb C)$ of upper triangular $2\times2$ matrices
\cite{TangZhang2014}. In the nilpotent setting, Burde, Ender, and Moens
classified the case in which both members of the post-Lie pair are the
three-dimensional Heisenberg Lie algebra \cite{BurdeEnderMoens2018}.

In this paper we study the complex four-dimensional oscillator Lie algebra.
Its real counterpart and associated Lie groups have a well-developed
structure theory; see Biggs and Remsing \cite{BiggsRemsing2014}.
Oscillator Lie algebras also provide examples of quadratic Lie algebras on
which Lie bialgebra structures and Yang--Baxter equations can be studied
explicitly \cite{BoucettaMedina2011}. Directly related to the present problem,
Jiang and Tang have classified post-Lie products on real oscillator
algebras subject to a diagonal condition in a standard basis, with
applications to Rota--Baxter operators and Yang--Baxter equations
\cite{JiangTang2026}. Here we work over $\mathbb C$ in dimension four and
consider every bilinear product satisfying the post-Lie identities. Our
objective is to determine its isomorphism class under the full automorphism
group of the fixed Lie algebra.

Throughout the paper, the fixed Lie algebra is
\begin{equation}\label{osc}
 \g=\C x\oplus\C y\oplus\C z\oplus\C t, \qquad \br{x}{y}=y,\quad \br{x}{z}=-z,\quad \br{y}{z}=t,
\end{equation}
with all other basis brackets determined by skew-symmetry or zero. We use the following convention for left post-Lie products.

\begin{definition}\label{def of post-Lie algebra}
  A (left) post-Lie algebra $(V,[,],\cdot)$ consists of a Lie algebra $(V,[,])$ over a field $K$ and a $K$-bilinear product $a\cdot b$ satisfying
  \begin{equation}\label{left post-Lie product eq1}
    a\cdot [b,c] =[a\cdot b,c]+[b,a\cdot c],
  \end{equation}
  \begin{equation}\label{left post-Lie product eq2}
    [a,b]\cdot c = a\cdot(b\cdot c)-b\cdot(a\cdot c)-\langle a,b\rangle\cdot c
  \end{equation}
  for all $a,b,c\in V$, where $\langle a,b\rangle=a\cdot b- b\cdot a$. We also say that $(V,[,],\cdot)$ is a post-Lie algebra structure on the Lie algebra $(V,[,])$. 
\end{definition}

\begin{definition}
   Let $(V,[,]_{V},\cdot)$ and $(W,[,]_{W},\cdot')$ be post-Lie algebras. An isomorphism of post-Lie algebras is a linear bijection $\varphi: V\longrightarrow W$ such that, for all $u,v\in V$,
   \begin{equation*}
     \varphi([u,v]_{V})=[\varphi(u),\varphi(v)]_{W},\qquad \varphi(u\cdot v)=\varphi(u)\cdot'\varphi(v).
   \end{equation*}
Thus $\varphi$ is simultaneously a Lie algebra isomorphism and an isomorphism of the two bilinear products.
\end{definition}

The following standard construction is recalled from~\cite{BurdeDekimpeVercammen2012}.
\begin{proposition}
   Let $(V,[,],\cdot)$ be a post-Lie algebra. Then the bracket
   \begin{equation}\label{induced Lie bracket}
     [a,b]_{\cdot}=[a,b]+\langle a,b\rangle,
   \end{equation}
defines another Lie algebra structure on $V$, where $\langle a,b\rangle= a\cdot b-b\cdot a$. Furthermore, if two post-Lie algebras $(V,[,],\cdot_{1})$ and $(V,[,],\cdot_{2})$ on the same Lie algebra $(V,[,])$ are isomorphic, then the two induced Lie algebras $(V,[,]_{\cdot_{1}})$ and $(V,[,]_{\cdot_{2}})$ are isomorphic.
\end{proposition}

\begin{remark}
  The left multiplications of the post-Lie algebra $(V,[,],\cdot)$ are denoted by $\mathcal{L}_{a}$, that is, we have $\mathcal{L}_{a}(b) = a\cdot b$ for all $a, b \in  V$. By \eqref{left post-Lie product eq1}, we see that every operator $\mathcal{L}_{a}$ is a derivation of the Lie algebra $(V,[,])$. By \eqref{left post-Lie product eq2}, we have that 
  \begin{equation}\label{left post-Lie product eq2'}
    [\mathcal{L}_{a},\mathcal{L}_{b}]=\mathcal{L}_{[a,b]_{\cdot}}.
  \end{equation}
\end{remark}

The algebra $\g$ is solvable and non-nilpotent, with centre
$\mathcal Z(\g)=\mathbb Ct$ and Heisenberg derived ideal
$\g'=\operatorname{span}\{y,z,t\}$. Thus its characteristic flag
\[
 \mathbb Ct\subset\g'\subset\g
\]
provides a natural starting point for the classification. Let
$\mathcal P$ denote the set of post-Lie products on $\g$. Every left
multiplication belongs to the five-dimensional algebra $\Der(\g)$, so a
product is specified by twenty coefficients. The remaining post-Lie
identity gives thirty polynomial equations. These equations make
$\mathcal P$ an affine algebraic set, and transport of structure gives an
action of $\Aut(\g)$ on $\mathcal P$. The required classification is therefore
the determination of the orbit set
\[
 \mathcal P/\Aut(\g).
\]
We compute the full automorphism group as the union of a subgroup $G^+$
and a second component represented by an involution interchanging $y$ and
$z$. Keeping this second component in the calculation is necessary for
the isomorphism problem.

Our first invariant is the vanishing or nonvanishing of $\mathcal L_t$.
Although $t$ is central for the fixed bracket, the operator
$\mathcal L_t$ need not vanish. When it is nonzero, the post-Lie identities
and the automorphism action reduce it to one of the operators
\[
 S_r=D(1,r,0,0,0)\quad(r\in\mathbb C),
 \qquad Q=D(0,0,0,1,0),
\]
where $D(\alpha,\beta,\gamma,\delta,\varepsilon)$ denotes the derivation in
\eqref{eq:der-normal-form}. In particular, $\mathcal L_t$ is either
semisimple or nonzero nilpotent with square zero.
The exceptional values $r=0,1,2$ have different stabilizers and are treated
separately. Solving the equations and then using these stabilizers yields
the pairwise non-isomorphic representatives in Theorem~\ref{thm:32}.

When $\mathcal L_t=0$, we use the number of nonzero diagonal columns among
$p_y^{\mathrm d}$ and $p_z^{\mathrm d}$, in the coefficient notation of
Section~\ref{sec:preliminaries}. This number is invariant under
$\Aut(\g)$. The case of two nonzero columns consists of exactly four
isomorphism classes, while the case of one nonzero column is described
by five families with explicit parameter ranges and no further
identifications; see Theorems~\ref{thm:zero-two} and~\ref{thm:zero-one}.
When both columns vanish, the remaining coefficients separate into
essential parameters $\theta$ and a vector $w\in\mathbb C^3$.
The unipotent subgroup acts on $w$ by translations through a subspace
$N_\theta$. After passing to $W_\theta=\mathbb C^3/N_\theta$, the remaining
$G^+$-equivalence is the action of an explicitly given torus $T_\theta$.
Theorem~\ref{thm:zero-zero} specifies all further identifications arising
from the second component of $\Aut(\g)$. This gives a complete isomorphism
criterion also on the final stratum, where we retain the explicit quotient
description instead of choosing one vector in each residual orbit.

The paper is organized as follows. Section~\ref{sec:preliminaries}
determines the derivations, derives the defining polynomial equations,
and computes the automorphism action and basic orbit invariants.
Section~\ref{sec:classification} gives the classification: it first treats
nonzero central left multiplication, then the three diagonal-column
strata with $\mathcal L_t=0$, including the residual quotient actions and
the identifications between their orbits.

\section{Preliminaries for post-Lie algebras on \texorpdfstring{$\g$}{d4}}\label{sec:preliminaries}
\subsection{Derivations of \texorpdfstring{$\g$}{d4}}
\begin{lemma}\label{lem:derivations}
Every derivation of $\g$ is uniquely of the form $D(\alpha,\beta,\gamma,\delta,\varepsilon)$, with $\alpha,\beta,\gamma,\delta,\varepsilon\in\mathbb{C}$, defined by
\begin{equation}\label{eq:der-normal-form}
D(x)=\gamma t-\delta z-\varepsilon y, \quad D(y)=(\beta-\alpha)y+\delta t, \quad D(z)=\alpha z+\varepsilon t, \quad D(t)=\beta t .
\end{equation}
\end{lemma}

\begin{proof}
The centre $\mathcal{Z}(\g)=\mathbb{C}t$ and the derived ideal $\g'=[\g,\g]=\operatorname{span}\{y,z,t\}$ are characteristic ideals. Indeed, if $u\in\mathcal{Z}(\g)$ then for every $v\in\g$, $[D(u),v]=D([u,v])-[u,D(v)]=0$, which imply $D(\mathcal{Z}(\g))\subseteq\mathcal{Z}(\g)$. Moreover, $D(\g')=D([\g,\g])\subseteq[D(\g),\g]+[\g,D(\g)]\subseteq[\g,\g]=\g'$. Hence every derivation $D$ preserves the flag $\mathbb{C}t\subset\operatorname{span}\{y,z,t\}\subset\g$ and therefore has the form
\begin{equation}\label{eq:der-ansatz}
\begin{aligned}
D(x)&=px+qy+rz+st, &\qquad D(y)&=ay+cz+ut,\\
D(z)&=vy+bz+wt, &\qquad D(t)&=\beta t,
\end{aligned}
\end{equation}
where $p,q,r,s,a,c,u,v,b,\beta\in\mathbb{C}$.

For an endomorphism $D$ of $\g$, the derivation identity is
\begin{equation*}
  D([u,v])=[D(u),v]+[u,D(v)],\qquad u,v\in\g .
\end{equation*}
Equivalently, the bilinear map:
\[
\varphi_{D}(u,v)\;=\;D([u,v])-[D(u),v]-[u,D(v)],\qquad u,v\in\g .
\]
vanishes identically. By bilinearity and skew-symmetric, it suffices to verify the derivation identity on pairs of basis vectors $(x,y)$, $(x,z)$, $(y,z)$, $(x,t)$, $(y,t)$, $(z,t)$. Moreover, since centre $\mathcal{Z}(\g)=\mathbb{C}t$ is characteristic, hence only the pairs $(x,y)$, $(x,z)$, $(y,z)$ need to be considered. Substituting Eq.\eqref{eq:der-ansatz} into the derivation identity for the three remaining pairs, we obtain
\begin{equation}\label{eq:der-system}
\begin{aligned}
\varphi_{D}(x,y)&=-p\,y+2c\,z+(u+r)\,t=0,\\
\varphi_{D}(x,z)&=p\,z-2v\,y-(w+q)\,t=0 ,\\
\varphi_{D}(y,z)&=(\beta-a-b)\,t=0,
\end{aligned}
\end{equation}
which yields 
\begin{equation*}
  p=0, \quad  c=0, \quad u=-r, \quad v=0, \quad w=-q, \quad \beta=a+b. 
\end{equation*}
Setting $ \alpha:=b, \beta:=a+b, \gamma:=s, \delta:=-r, \varepsilon:=-q $, then every derivation of $\g$ has the form $D(\alpha,\beta,\gamma,\delta,\varepsilon)$, with $\alpha,\beta,\gamma,\delta,\varepsilon\in\mathbb{C}$, defined by
\begin{equation*}
D(x)=\gamma t-\delta z-\varepsilon y, \quad D(y)=(\beta-\alpha)y+\delta t,\quad D(z)=\alpha z+\varepsilon t, \quad D(t)=\beta t .
\end{equation*}

Conversely, substituting Eq.\eqref{eq:der-normal-form} into the derivation identity shows that every endomorphism of the form Eq.\eqref{eq:der-normal-form} has $\varphi_{D}=0$ on all basis pairs. Therefore, it is a derivation of $\g$.
\end{proof}

\begin{remark}
$\operatorname{Der}(\g)$ is a $5$-dimensional complex vector space with basis
\[
D(1,0,0,0,0),\quad D(0,1,0,0,0),\quad D(0,0,1,0,0),\quad D(0,0,0,1,0),\quad D(0,0,0,0,1),
\]
and the matrix of $D(\alpha,\beta,\gamma,\delta,\varepsilon)$ in the ordered basis $(x,y,z,t)$ is
\begin{equation}\label{eq:der-matrix}
D(\alpha,\beta,\gamma,\delta,\varepsilon)=
\begin{pmatrix}
0 & 0 & 0 & 0\\
-\varepsilon & -\alpha+\beta & 0 & 0\\
-\delta & 0 & \alpha & 0\\
\gamma & \delta & \varepsilon & \beta
\end{pmatrix}.
\end{equation}
Direct multiplication gives
\begin{equation}\label{comm}
  [D(\alpha,\beta,\gamma,\delta,\varepsilon),D(\alpha',\beta',\gamma',\delta',\varepsilon')]=D(0,0,\beta\gamma'-\gamma\beta',\alpha\delta'-\alpha'\delta, (\beta-\alpha)\varepsilon'+(\alpha'-\beta')\varepsilon).
\end{equation}
\end{remark}

\subsection{Characterizing system of equations for the post-Lie products on \texorpdfstring{$\g$}{d4}}
  Let $\mathcal{P}$ denote the set of post-Lie algebra structures on $\g$. By Lemma \ref{lem:derivations}, each $\mathcal{L}_u$ is uniquely of the form $\mathcal{L}_u=D(\alpha_u,\beta_u,\gamma_u,\delta_u,\varepsilon_u)$, where for $(\alpha,\beta,\gamma,\delta,\varepsilon)\in\mathbb{C}^5$,
\begin{equation*}\label{eq:Dmatrix}
\begin{aligned}
D(\alpha,\beta,\gamma,\delta,\varepsilon):\quad x\mapsto\gamma t-\delta z-\varepsilon y,\quad  y\mapsto(\beta-\alpha)y+\delta t,\quad z\mapsto\alpha z+\varepsilon t,\quad  t\mapsto\beta t .
\end{aligned}
\end{equation*}
We identify $\mathcal{P}$ with the set of all tuples $(p_x,p_y,p_z,p_t)$, $p_u\in\mathbb{C}^5$, satisfying Eq.\eqref{left post-Lie product eq1} and Eq.\eqref{left post-Lie product eq2}, where
\[
p_u=(\alpha_u,\beta_u,\gamma_u,\delta_u,\varepsilon_u),\qquad p_u^{\mathrm{d}}:=(\alpha_u,\beta_u)^{\mathsf{T}},
\]
the pair $p_u^{\mathrm{d}}$ being called the diagonal column of $p_u$. $\mathbf{0}$ denotes the zero column $(0,0,0,0,0)$.

Every post-Lie product must have the following form
\begin{equation}\label{form of post-Lie product}
 \begin{aligned}
     x\cdot x&=-\varepsilon_{x}y-\delta_{x}z+\gamma_{x}t, &\quad x\cdot y&=(-\alpha_{x}+\beta_{x})y+\delta_{x}t, \\
     x\cdot z&=\alpha_{x}z+\varepsilon_{x}t, &\quad x\cdot t&=\beta_{x}t,\\
      y\cdot x&=-\varepsilon_{y}y-\delta_{y}z+\gamma_{y}t, &\quad y\cdot y&=(-\alpha_{y}+\beta_{y})y+\delta_{y}t, \\
     y\cdot z&=\alpha_{y}z+\varepsilon_{y}t, &\quad y\cdot t&=\beta_{y}t,\\
     z\cdot x&=-\varepsilon_{z}y-\delta_{z}z+\gamma_{z}t, &\quad z\cdot y&=(-\alpha_{z}+\beta_{z})y+\delta_{z}t, \\
     z\cdot z&=\alpha_{z}z+\varepsilon_{z}t, &\quad z\cdot t&=\beta_{z}t,\\
     t\cdot x&=-\varepsilon_{t}y-\delta_{t}z+\gamma_{t}t, &\quad t\cdot y&=(-\alpha_{t}+\beta_{t})y+\delta_{t}t, \\
     t\cdot z&=\alpha_{t}z+\varepsilon_{t}t, &\quad t\cdot t&=\beta_{t}t.
  \end{aligned}
\end{equation}
Here $\alpha_{i},\beta_{i},\gamma_{i},\delta_{i},\varepsilon_{i}\in \mathbb{C}, i\in \{x,y,z,t\}$. Conversely, every product of the form Eq.\eqref{form of post-Lie product} automatically satisfies Eq.\eqref{left post-Lie product eq1}, it remains to impose Eq.\eqref{left post-Lie product eq2}.

Substituting the product Eq.\eqref{form of post-Lie product} into Eq.\eqref{left post-Lie product eq2'}, for the pairs $(x,y)$ gives the following system:
\begin{equation}\label{post-lie product x,y}
\left\{
\begin{aligned}
\alpha_t\delta_x+\beta_x\alpha_y+\alpha_y\varepsilon_y+\alpha_y+\alpha_z\delta_y-\alpha_t\gamma_y-\alpha_x\alpha_y &= 0 \\
\beta_t\delta_x+\beta_x\beta_y+\beta_y\varepsilon_y+\beta_y+\beta_z\delta_y-\beta_t\gamma_y-\alpha_x\beta_y &= 0,\\
\gamma_t\delta_x+\gamma_x\beta_y+\gamma_y\varepsilon_y+\gamma_y+\gamma_z\delta_y-\gamma_t\gamma_y-\alpha_x\gamma_y &= 0,\\
\delta_t\delta_x+\beta_x\delta_y+\alpha_y\delta_x+\delta_y\varepsilon_y+\delta_y\delta_z+\delta_y-\delta_t\gamma_y-2\alpha_x\delta_y&= 0,\\
\varepsilon_t\delta_x+\beta_y\varepsilon_x+\delta_y\varepsilon_z+\varepsilon_y^2+\varepsilon_y-\varepsilon_t\gamma_y-\alpha_y\varepsilon_x&= 0,
\end{aligned}
\right.
\end{equation}
for the pairs $(x,z)$ gives the following system:
\begin{equation}\label{post-lie product x,z}
\left\{
\begin{aligned}
\alpha_t\varepsilon_x+\alpha_x\alpha_z+\alpha_y\varepsilon_z+\alpha_z\delta_z-\alpha_z-\alpha_t\gamma_z&= 0,\\
\beta_t\varepsilon_x+\alpha_x\beta_z+\beta_y\varepsilon_z+\beta_z\delta_z-\beta_z-\beta_t\gamma_z &= 0,\\
\gamma_t\varepsilon_x+\alpha_x\gamma_z+\gamma_x\beta_z+\gamma_y\varepsilon_z+\gamma_z\delta_z-\gamma_z-\gamma_t\gamma_z-\beta_x\gamma_z&= 0,\\
\delta_t\gamma_z+\delta_z-\alpha_z\delta_x-\delta_y\varepsilon_z-\delta_z^2-\delta_t\varepsilon_x&= 0,\\
\varepsilon_t\gamma_z+\varepsilon_z+\beta_x\varepsilon_z+\alpha_z\varepsilon_x-\delta_z\varepsilon_z-\varepsilon_t\varepsilon_x-2\alpha_x\varepsilon_z-\beta_z\varepsilon_x-\varepsilon_y\varepsilon_z&= 0,\\
\end{aligned}
\right.
\end{equation}
for the pairs $(x,t)$ gives the following system:
\begin{equation}\label{post-lie product x,t}
\left\{
\begin{aligned}
 \alpha_t\gamma_t-\alpha_t\beta_x-\alpha_z\delta_t-\alpha_y\varepsilon_t &= 0,\\
  \beta_t\gamma_t-\beta_t\beta_x-\beta_z\delta_t-\beta_y\varepsilon_t &= 0,\\
 \gamma_t^2-\beta_t\gamma_x-\gamma_z\delta_t-\gamma_y\varepsilon_t &= 0,\\
 \gamma_t\delta_t+\alpha_x\delta_t-\beta_x\delta_t-\delta_z\delta_t-\delta_y\varepsilon_t-\alpha_t\delta_x &= 0,\\
 \alpha_t\varepsilon_x+\gamma_t\varepsilon_t-\beta_t\varepsilon_x-\delta_t\varepsilon_z-\alpha_x\varepsilon_t-\varepsilon_y\varepsilon_t &= 0,\\
\end{aligned}
\right.
\end{equation}
for the pairs $(y,z)$ gives the following system:
\begin{equation}\label{post-lie product y,z}
\left\{
\begin{aligned}
\alpha_t\delta_z+\alpha_y\beta_z-\alpha_t\varepsilon_y-\alpha_t-2\alpha_y\alpha_z&= 0,\\
\beta_t\delta_z+\beta_y\beta_z-\beta_t-\alpha_y\beta_z-\alpha_z\beta_y-\beta_t\varepsilon_y &= 0,\\
\gamma_t\delta_z+\beta_y\gamma_z-\gamma_t-\alpha_y\gamma_z-\alpha_z\gamma_y-\gamma_t\varepsilon_y &= 0,\\
\delta_z\delta_t+\beta_z\delta_y-\delta_t-2\alpha_z\delta_y-\delta_t\varepsilon_y &= 0,\\
\delta_z\varepsilon_t+\beta_y\varepsilon_z-\varepsilon_t-2\alpha_y\varepsilon_z-\varepsilon_t\varepsilon_y &= 0,\\
\end{aligned}
\right.
\end{equation}
for the pairs $(y,t)$ gives the following system:
\begin{equation}\label{post-lie product y,t}
\left\{
\begin{aligned}
\alpha_t\delta_t-\alpha_t\alpha_y-\alpha_t\beta_y+\alpha_y\beta_t&= 0,\\
\beta_t\delta_t-\alpha_t\beta_y&= 0,\\
\alpha_t\gamma_y-\gamma_t\delta_t&= 0,\\
\beta_t\delta_y+\delta_t^2+\alpha_y\delta_t-\beta_y\delta_t-2\alpha_t\delta_y&= 0,\\
\delta_t\varepsilon_t-\alpha_y\varepsilon_t&= 0,\\
\end{aligned}
\right.
\end{equation}
for the pairs $(z,t)$ gives the following system:
\begin{equation}\label{post-lie product z,t}
\left\{
\begin{aligned}
\alpha_t\varepsilon_t+\alpha_z\alpha_t-\beta_z\alpha_t&= 0,\\
\alpha_t\beta_z+\beta_t\varepsilon_t-\beta_z\beta_t&= 0,\\
\alpha_t\gamma_z-\beta_t\gamma_z+\gamma_t\varepsilon_t&= 0,\\
\delta_t\varepsilon_t+\alpha_z\delta_t-\beta_z\delta_t&= 0,\\
2\alpha_t\varepsilon_z-\beta_t\varepsilon_z+\varepsilon_t^2-\alpha_z\varepsilon_t&= 0.
\end{aligned}
\right.
\end{equation}
Therefore, we have following Theorem:
\begin{theorem}
  The product Eq.\eqref{form of post-Lie product} is post-Lie product if and only if the system \eqref{post-lie product x,y}--\eqref{post-lie product z,t} hold.
\end{theorem}

\subsection{Automorphism action and orbit invariants}\label{sec:auto}
\begin{proposition}\label{prop:automorphisms}
Let $G^{+}=\bigl\{\,\varphi_{a,b,c,d,e}\;:\;a,b,c\in\mathbb{C},\ d,e\in\mathbb{C}^{*}\,\bigr\}$, where $\varphi_{a,b,c,d,e}$ is the linear map defined by
\begin{equation}\label{eq:Gplus}
\varphi_{a,b,c,d,e}:\quad x\mapsto x+ay+bz+ct,\quad y\mapsto d\,(y-bt),\quad z\mapsto e\,(z-at),\quad t\mapsto de\,t .
\end{equation}
Then $G^{+}$ is a subgroup of $\operatorname{Aut}(\g)$, and $\operatorname{Aut}(\g)$ is the disjoint union $\operatorname{Aut}(\g)=G^{+}\cup s\,G^{+}$, where $s$ is the involution
\begin{equation}\label{eq:involution}
s(x)=-x,\qquad s(y)=z,\qquad s(z)=y,\qquad s(t)=-t .
\end{equation}
In particular, every automorphism of $\g$ lies in exactly one of the two sets $G^{+}$ and $sG^{+}$.
\end{proposition}

\begin{proof}
The derived ideal $\g'$ and the centre $\mathcal{Z}(\g)$ are characteristic subspaces, so every $\varphi\in\operatorname{Aut}(\g)$ satisfies $\varphi(\g')=\g', \varphi\bigl(\mathcal{Z}(\g)\bigr)=\mathcal{Z}(\g)$. Hence $\varphi$ induces:
\begin{enumerate}
  \item[(i)] a linear automorphism of the one-dimensional quotient  $\g/\g'=\mathbb{C}x_{\!*}$, where $x_{\!*}$ is the class of $x$ in $\g/\g'$, hence a scalar $\varepsilon\in\mathbb{C}^{*}$ with
        \begin{equation}\label{eq:epsilon}
        \varphi(x)\equiv \varepsilon x \pmod{\g'};
        \end{equation}
  \item[(ii)] an invertible linear map $\bar\varphi$ of the two-dimensional quotient $\g'/\mathbb{C}t$, with basis $(\bar y,\bar z)$;
  \item[(iii)] a scalar $\kappa\in\mathbb{C}^{*}$ with $\varphi(t)=\kappa t$.
\end{enumerate}

The identity $\varphi([u,v])=[\varphi(u),\varphi(v)]$ yields $\varphi\circ\operatorname{ad}_u=\operatorname{ad}_{\varphi(u)}\circ\,\varphi$ for all $u\in\g$. Write $\varphi(x)=\varepsilon x+w$ with $w\in\g'$. Since $[\g',\g']=\mathbb{C}t$ and $\varphi(v)\in\g'$ for $v\in\g'$, we have $[w,\varphi(v)]\in\mathbb{C}t$, passing to the quotient $\g'/\mathbb{C}t$ therefore yields $\bar\varphi\circ\overline{\operatorname{ad}}_x =\varepsilon\,\overline{\operatorname{ad}}_x\circ\bar\varphi$, where $\overline{\operatorname{ad}}_x$ denotes the operator induced by
$\operatorname{ad}_x$ on $\g'/\mathbb{C}t$. By Eq.\eqref{osc}, $\overline{\operatorname{ad}}_x$ is diagonal with eigenvalues $1$ (on $\bar y$) and $-1$ (on $\bar z$). The preceding identity shows that $\overline{\operatorname{ad}}_x$ and $\varepsilon\,\overline{\operatorname{ad}}_x$ are similar, hence have the same spectrum: $\{1,-1\}=\{\varepsilon,-\varepsilon\}$. Thus $\varepsilon=\pm1$.

Assume that $\varepsilon=1$. Then $\bar\varphi$ commutes with $\overline{\operatorname{ad}}_x$ and therefore preserves its eigenspaces $\mathbb{C}\bar y$ and $\mathbb{C}\bar z$, which belong to distinct eigenvalues. Hence there exist scalars $a,b,c,p,q\in\mathbb{C}$ and $d,e\in\mathbb{C}^{*}$ such that
\[
\varphi(x)=x+ay+bz+ct,\quad \varphi(y)=dy+pt,\quad \varphi(z)=ez+qt,\quad \varphi(t)=\kappa t .
\]
We now impose the preservation of the brackets Eq.\eqref{osc}.

Since $t$ is central and $[z,y]=-t$, we obtain
\[
[\varphi(x),\varphi(y)]=d\,[\,x+ay+bz+ct,\ y\,]+p\,[\,x+ay+bz+ct,\ t\,]=d\,(y-bt),
\]
whereas $\varphi([x,y])=\varphi(y)=dy+pt$. Equating the two expressions gives $p=-db$. Similarly,
\[
[\varphi(x),\varphi(z)]=e\,[\,x+ay+bz+ct,\ z\,]=e\,(-z+at),
\]
because $[y,z]=t$, while $\varphi([x,z])=\varphi(-z)=-ez-qt$, hence $q=-ea$. Finally, using $[y,t]=[z,t]=0$, we have
\[
[\varphi(y),\varphi(z)]=[dy+pt,\,ez+qt]=de\,[y,z]=de\,t,\quad \varphi([y,z])=\varphi(t)=\kappa t,
\]
so $\kappa=de$. Substituting $p=-db$, $q=-ea$ and $\kappa=de$ shows that $\varphi=\varphi_{a,b,c,d,e}$ is of the form Eq.\eqref{eq:Gplus}.

Fix $a,b,c\in\mathbb{C}$ and $d,e\in\mathbb{C}^{*}$. With respect to the basis $(x,y,z,t)$ the matrix of $\varphi_{a,b,c,d,e}$ is lower triangular with diagonal $(1,d,e,de)\in(\mathbb{C}^{*})^{4}$. In particular $\det\varphi_{a,b,c,d,e}=d^{2}e^{2}\neq0$, thus the map is invertible. According to Eq.\eqref{osc} and centre $\mathcal{Z}(\g)=\mathbb{C}t$, we obtain
\[
[\varphi_{a,b,c,d,e}(x),\varphi_{a,b,c,d,e}(y)]=d(y-bt)=\varphi_{a,b,c,d,e}([x,y]),
\]
\[
[\varphi_{a,b,c,d,e}(x),\varphi_{a,b,c,d,e}(z)]=e(-z+at)=\varphi_{a,b,c,d,e}([x,z]),
\]
\[
[\varphi_{a,b,c,d,e}(y),\varphi_{a,b,c,d,e}(z)]=de\,t=\varphi_{a,b,c,d,e}([y,z]).
\]
The brackets of all remaining pairs of basis vectors are preserved as well. If $u\in\{x,y,z\}$ then $[u,t]=0=[\varphi(u),\varphi(t)]$ because $\varphi(t)=de\,t$ is central, and the relations $[y,x]=-y$, $[z,x]=z$, $[z,y]=-t$ follow from those already verified by skew-symmetry. By bilinearity, $\varphi_{a,b,c,d,e}$ preserves the bracket on all of $\g$, hence $\varphi_{a,b,c,d,e}\in\operatorname{Aut}(\g)$.

Moreover, a straightforward computation gives
\begin{equation}\label{eq:composition}
\varphi_{a,b,c,d,e}\circ\varphi_{a',b',c',d',e'} =\varphi_{\,a+da',\ b+eb',\ c+dec'-a'bd-aeb',\ dd',\ ee'},
\end{equation}
which shows that $G^{+}$ is closed under composition $\circ$. The identity map is $\varphi_{0,0,0,1,1}$, and Eq.\eqref{eq:composition} yields
\begin{equation}\label{inverse of auto}
  \varphi_{a,b,c,d,e}^{\,-1}=\varphi_{-\frac{a}{d},\ -\frac{b}{e},\ -\frac{c+2ab}{de},\ \frac{1}{d},\ \frac{1}{e}} \in G^{+}.
\end{equation}
Therefore $G^{+}$ is a subgroup of $\operatorname{Aut}(\g)$.

Since $s^{2}=\operatorname{id}$, the map $s$ of Eq.\eqref{eq:involution} is an involution, and it preserves the brackets Eq.\eqref{osc}:
\[
s([x,y])=s(y)=z=[-x,z]=[s(x),s(y)],
\]
\[
s([x,z])=s(-z)=-y=[-x,y]=[s(x),s(z)],
\]
\[
s([y,z])=s(t)=-t=[z,y]=[s(y),s(z)].
\]
By bilinearity and skew-symmetry, $s\in\operatorname{Aut}(\g)$. Note that $s$ acts as $-\operatorname{id}$ on $\g/\g'$, i.e.\ its scalar Eq.\eqref{eq:epsilon} equals $-1$.

Now let $\varphi\in\operatorname{Aut}(\g)$ with $\varepsilon=-1$. Then $s\circ\varphi$ induces the scalar $(-1)(-1)=1$ on $\g/\g'$, thus $s\circ\varphi\in G^{+}$, which imply $\varphi=s\circ(s\circ\varphi)\in sG^{+}$. Therefore, $\operatorname{Aut}(\g)=G^{+}\cup sG^{+}$. The scalar induced on the one-dimensional quotient $\g/\g'$ equals $1$ for every element of $G^{+}$ and equals $-1$ for every element of $sG^{+}$, hence $G^{+}\cap sG^{+}=\varnothing$, and each automorphism lies in exactly one of the two sets.
\end{proof}

\begin{definition}\label{def:iso}
Two products $\cdot,\cdot'\in\mathcal{P}$ are isomorphic if there exists $\varphi\in\Aut(\g)$ such that
\begin{equation}\label{eq:pullback}
\varphi(u\cdot v)=\varphi(u)\cdot'\varphi(v) \qquad(u,v\in\g).
\end{equation}
\end{definition}

\begin{proposition}\label{prop:action}
For $\varphi\in\Aut(\g)$ define $T_\varphi\colon\mathcal{P}\to \mathcal{P}$ by
\begin{equation}\label{eq:transport}
(T_\varphi \mathcal{L})_u=\varphi^{-1}\mathcal{L}_{\varphi(u)}\varphi, \qquad(u\in\g).
\end{equation}
Then:
\begin{enumerate}
\item[(i)] $T_\varphi \mathcal{L}$ belongs to $\mathcal{P}$. Explicitly, $\mathcal{L}'_u \in\Der(\g)$ for every $u$ and $[\mathcal{L}'_u,\mathcal{L}'_v]=\mathcal{L}'_{[u,v]_{\cdot'}}$, where $u\cdot'v:=(T_\varphi \mathcal{L})_u(v)$;
\item[(ii)] $T$ is a right action of $\Aut(\g)$ on $\mathcal{P}$: $T_\varphi(T_\psi \mathcal{L})=T_{\psi\varphi}\mathcal{L}$;
\item[(iii)] $\mathcal{L}'=T_\varphi \mathcal{L}$ if and only if $\varphi(u\cdot'v)= \varphi(u)\cdot\varphi(v)$ for all $u,v\in\g$, that is, if and only if $\varphi\colon(\g,[,],\cdot')\to (\g,[,],\cdot)$ is an isomorphism of post-Lie algebras.  In particular, $\cdot\cong\cdot'$ if and only if the corresponding points of $\mathcal{P}$ lie in the same $T$-orbit.
\end{enumerate}
\end{proposition}

\begin{proof}
(i) Since $\varphi$ is a Lie algebra automorphism, conjugation by $\varphi$ preserves $\Der(\g)$, thus $\mathcal{L}'_u\in\Der(\g)$.  Moreover, using Eq.\eqref{left post-Lie product eq1}, Eq.\eqref{left post-Lie product eq2} for $\mathcal{L}$ and the relation $u\cdot'v=\varphi^{-1}\bigl(\varphi(u)\cdot\varphi(v)\bigr)$ obtained from Eq.\eqref{eq:transport}, we have
\[
[\mathcal{L}'_u,\mathcal{L}'_v] =\varphi^{-1}\,[\mathcal{L}_{\varphi(u)},\mathcal{L}_{\varphi(v)}]\,\varphi =\varphi^{-1}\mathcal{L}_{[\varphi(u),\varphi(v)]_{\cdot}}\varphi =\mathcal{L}'_{[u,v]_{\cdot'}}.
\]

(ii) For all $u\in\g$,
\[
\bigl(T_\varphi(T_\psi \mathcal{L})\bigr)_u =\varphi^{-1}\bigl(\psi^{-1}\mathcal{L}_{\psi(\varphi(u))}\psi\bigr)\varphi =(\psi\varphi)^{-1}\mathcal{L}_{(\psi\varphi)(u)}(\psi\varphi) =(T_{\psi\varphi}\mathcal{L})_u .
\]

(iii) Assume $\mathcal{L}'=T_\varphi \mathcal{L}$.  Then, for all $u,v$,
\[
\varphi(u\cdot'v)=\varphi\bigl(\varphi^{-1}\mathcal{L}_{\varphi(u)}\varphi(v)\bigr)=\mathcal{L}_{\varphi(u)}\varphi(v)=\varphi(u)\cdot\varphi(v).
\]
Conversely, if $\varphi(u\cdot'v)= \varphi(u)\cdot\varphi(v)$ for all $u,v\in\g$, applying $\varphi^{-1}$ to it yields $u\cdot'v=\varphi^{-1}\mathcal{L}_{\varphi(u)}\varphi(v)$, that is, $\mathcal{L}'=T_\varphi L$.  The final statement follows from (ii) together with Definition~\ref{def:iso}.
\end{proof}

\begin{proposition}\label{prop:coordinates}
Under the identification of $\mathcal{P}$ with coefficient tuples, the action $T$ is given as follows.
\begin{enumerate}
\item[(a)] If $\varphi\in G^+$ is as in Eq.\eqref{eq:Gplus}, then
\begin{equation}\label{eq:conjugation}
\varphi^{-1}D(\alpha,\beta,\gamma,\delta,\varepsilon)\varphi=D\Big(\alpha,\beta,\frac{\gamma+\beta(ab+c)}{de},\frac{\delta-\alpha b}{e},\frac{\varepsilon+a(\alpha-\beta)}{d}\Big).
\end{equation}

\item[(b)] If $\varphi=s$, where $s$ is the involution as in Eq.\eqref{eq:involution} then
\begin{equation}\label{eq:swapfull}
\begin{aligned}
p'_x&=(\alpha_x-\beta_x,\ -\beta_x,\ -\gamma_x,\ \varepsilon_x,\ \delta_x),\qquad& p'_y&=(-\alpha_z+\beta_z,\ \beta_z,\ \gamma_z,\ -\varepsilon_z,\ -\delta_z),\\
p'_z&=(-\alpha_y+\beta_y,\ \beta_y,\ \gamma_y,\ -\varepsilon_y,\ -\delta_y),\qquad& p'_t&=(\alpha_t-\beta_t,\ -\beta_t,\ -\gamma_t,\ \varepsilon_t,\ \delta_t).
\end{aligned}
\end{equation}
\end{enumerate}
\end{proposition}

\begin{proof}
Suppose $\varphi\in G^+$, write $\varphi^{-1}D(\alpha,\beta,\gamma,\delta,\varepsilon)\varphi=D(\alpha',\beta',\gamma',\delta',\varepsilon')$. Since $\varphi(x)=x+ay+bz+ct$, then we have $D(\alpha,\beta,\gamma,\delta,\varepsilon)\varphi(x)=\bigl(-\varepsilon+a(\beta-\alpha)\bigr)y+(b\alpha-\delta)z+ \bigl(\gamma+a\delta+b\varepsilon+c\beta\bigr)t$. By Eq.\eqref{inverse of auto} we obtain
\[
\varphi^{-1}D(\alpha,\beta,\gamma,\delta,\varepsilon)\varphi(x) =\frac{-\varepsilon+a(\beta-\alpha)}{d}\,y+\frac{b\alpha-\delta}{e}\,z+\frac{\gamma+\beta(ab+c)}{de}\,t .
\]
Comparing with $D(\alpha',\beta',\gamma',\delta',\varepsilon')(x)=\gamma't-\delta'z-\varepsilon'y$ yields
\[
\varepsilon'=\frac{\varepsilon+a(\alpha-\beta)}{d},\qquad
\delta'=\frac{\delta-\alpha b}{e},\qquad
\gamma'=\frac{\gamma+\beta(ab+c)}{de}.
\]
Similarly, since $\varphi(y)=d(y-bt)$, $\varphi(z)=e(z-at)$ and $\varphi(t)=de\,t$, we have $D(\alpha,\beta,\gamma,\delta,\varepsilon)\varphi(y)=d\bigl[(\beta-\alpha)y+(\delta-b\beta)t\bigr]$, $D(\alpha,\beta,\gamma,\delta,\varepsilon)\varphi(z)=e\alpha z+e(\varepsilon-a\beta)t$ and $D(\alpha,\beta,\gamma,\delta,\varepsilon)\varphi(t)=de\,\beta t$, thus
\begin{equation*}
\begin{aligned}
\varphi^{-1}D(\alpha,\beta,\gamma,\delta,\varepsilon)\varphi(y)&=(\beta-\alpha)y+\frac{b(\beta-\alpha)+\delta-b\beta}{e}\,t=(\beta'-\alpha')y+\delta' t ,\\
\varphi^{-1}D(\alpha,\beta,\gamma,\delta,\varepsilon)\varphi(z)&=\alpha z+\frac{a\alpha+\varepsilon-a\beta}{d}\,t =\alpha' z+\varepsilon' t,\\
\varphi^{-1}D(\alpha,\beta,\gamma,\delta,\varepsilon)\varphi(t)&=\beta t=\beta' t.
\end{aligned}
\end{equation*}
Therefore, we have $\varphi^{-1}D(\alpha,\beta,\gamma,\delta,\varepsilon)\varphi=D\Big(\alpha,\beta,\frac{\gamma+\beta(ab+c)}{de},\frac{\delta-\alpha b}{e},\frac{\varepsilon+a(\alpha-\beta)}{d}\Big)$.

Assume $\varphi=s$, since $s^2=\mathrm{id}$, we have $s^{-1}=s$. A direct computation gives
\begin{align*}
(sD(\alpha,\beta,\gamma,\delta,\varepsilon)s)(x)&=s\bigl(\varepsilon y+\delta z-\gamma t\bigr)=\delta y+\varepsilon z+\gamma t,\\
(sD(\alpha,\beta,\gamma,\delta,\varepsilon)s)(y)&=s\bigl(\alpha z+\varepsilon t\bigr)=\alpha y-\varepsilon t,\\
(sD(\alpha,\beta,\gamma,\delta,\varepsilon)s)(z)&=s\bigl((\beta-\alpha)y+\delta t\bigr)=(\beta-\alpha)z-\delta t,\\
(sD(\alpha,\beta,\gamma,\delta,\varepsilon)s)(t)&=s(-\beta t)=\beta t,
\end{align*}
so that
\begin{equation}\label{eq:sconj}
s\,D(\alpha,\beta,\gamma,\delta,\varepsilon)\,s =D(\beta-\alpha,\ \beta,\ \gamma,\ -\varepsilon,\ -\delta).
\end{equation}
Now $s(x)=-x$, $s(y)=z$, $s(z)=y$, $s(t)=-t$, and $\mathcal{L}_{-u}=-\mathcal{L}_u$ by bilinearity. Applying Eq.\eqref{eq:sconj} to $\mathcal{L}_{s(u)}$ and using linearity in all five parameters,
\begin{equation*}
\begin{aligned}
\mathcal{L}'_x&=s\mathcal{L}_{-x}s=-(\,s\mathcal{L}_xs\,) =D(\alpha_x-\beta_x,\,-\beta_x,\,-\gamma_x,\,\varepsilon_x,\,\delta_x),\\
\mathcal{L}'_y&=s\mathcal{L}_{z}s =D(\beta_z-\alpha_z,\,\beta_z,\,\gamma_z,\,-\varepsilon_z,\,-\delta_z),\\
\mathcal{L}'_z&=s\mathcal{L}_{y}s =D(\beta_y-\alpha_y,\,\beta_y,\,\gamma_y,\,-\varepsilon_y,\,-\delta_y),\\
\mathcal{L}'_t&=s\mathcal{L}_{-t}s=-(\,s\mathcal{L}_ts\,) =D(\alpha_t-\beta_t,\,-\beta_t,\,-\gamma_t,\,\varepsilon_t,\,\delta_t),
\end{aligned}
\end{equation*}
which is Eq.\eqref{eq:swapfull}.
\end{proof}

\begin{lemma}\label{lem:diagonal}
Let $\mathcal{L},\mathcal{L}'\in\mathcal{P}$ with $\mathcal{L}'=T_\varphi \mathcal{L}$ for some $\varphi\in\mathrm{Aut}(\g)$. Then we have:
\begin{enumerate}
\item[(i)] $\mathcal{L}_t=0$ if and only if $\mathcal{L}'_t=0$.
\item[(ii)] Assume $\mathcal{L}_t=0$.  If $\varphi\in G^+$ as in Eq.\eqref{eq:Gplus}, then $p_y^{\prime\mathrm d}=(d\alpha_y,\ d\beta_y)^{\mathsf{T}}, \quad p_z^{\prime\mathrm d}=(e\alpha_z,\ e\beta_z)^{\mathsf{T}}$.\\ If $\varphi=s$ as in Eq.\eqref{eq:involution}, then $p_y^{\prime\mathrm d}=A\,p_z^{\mathrm{d}},\quad p_z^{\prime\mathrm d}=A\,p_y^{\mathrm{d}},\quad A=\begin{pmatrix}-1&1\\0&1\end{pmatrix}\in\mathrm{GL}(2,\mathbb{C})$.
\end{enumerate}
In both cases the number of nonzero columns among $p_y^{\mathrm d}$ and $p_z^{\mathrm d}$ is preserved, the configuration being preserved by $G^+$ and interchanged by $s$.
\end{lemma}

\begin{proof}
(i) The centre $\mathcal{Z}(\g)=\mathbb{C}t$, thus $\varphi(t)=\lambda t$ for some $\lambda\in\mathbb{C}^{*}$, and since $\xi\mapsto \mathcal{L}_\xi$ is linear, then we have
\[
\mathcal{L}'_t=\varphi^{-1}\mathcal{L}_{\varphi(t)}\varphi =\lambda\,\varphi^{-1}\mathcal{L}_t\varphi ,
\]
which gives $\mathcal{L}_t=0$ if and only if $\mathcal{L}'_t=0$.

(ii) Assume $\mathcal{L}_t=0$ and $\varphi\in G^+$.  Since $\varphi(y)=d(y-bt)$, we have $\mathcal{L}_{\varphi(y)}=d\,\mathcal{L}_y-db\,\mathcal{L}_t=d\,\mathcal{L}_y$, hence $\mathcal{L}'_y=d\,\varphi^{-1}\mathcal{L}_y\varphi$ by Eq.\eqref{eq:transport}, and according to Eq.\eqref{eq:conjugation},
\begin{align*}
\mathcal{L}'_y&=d\,D\Big(\alpha_y,\ \beta_y,\ \tfrac{\gamma_y+\beta_y(ab+c)}{de},\ \tfrac{\delta_y-\alpha_y b}{e},\ \tfrac{\varepsilon_y+a(\alpha_y-\beta_y)}{d}\Big)\\
&=D\Big(d\alpha_y,\ d\beta_y,\ \frac{\gamma_y+\beta_y(ab+c)}{e},\ \frac{d(\delta_y-\alpha_y b)}{e},\ \varepsilon_y+a(\alpha_y-\beta_y)\Big).
\end{align*}
In particular, $p_y^{\prime\mathrm d}=(d\alpha_y,d\beta_y)^{\mathsf{T}}$. Similarly, using $\varphi(z)=e(z-at)$, gives $p_z^{\prime\mathrm d}=(e\alpha_z,e\beta_z)^{\mathsf{T}}$.  Since $d,e\in\mathbb{C}^{*}$, a column is zero after applying $\varphi$ if and only if it was zero before, and the two columns are not interchanged.

For $\varphi=s$, Eq.\eqref{eq:swapfull} gives $p_y^{\prime\mathrm d}=A\,p_z^{\mathrm{d}}, p_z^{\prime\mathrm d}=A\,p_y^{\mathrm{d}}$, where $A=\begin{pmatrix}-1&1\\0&1\end{pmatrix}\in\mathrm{GL}(2,\mathbb{C})$, hence zero and nonzero columns are again preserved and the two columns being interchanged.

The concluding statement follows because $\operatorname{Aut}(\g)=G^{+}\cup s\,G^{+}$ by Proposition~\ref{prop:automorphisms}.
\end{proof}

\begin{example}\label{ex:T}
For $\lambda\in\C^{*}$ and $\mu\in\C$, take
\[
 \mathcal{L}_x=\mathcal{L}_y=0,\qquad \mathcal{L}_z=D(\mu,0,0,1,0),\qquad \mathcal{L}_t=D(0,\lambda,0,0,0).
\]
The nonzero products are
\[
 z\cdot x=-z,\quad z\cdot y=-\mu y+t,\quad z\cdot z=\mu z,
 \quad t\cdot y=\lambda y,\quad t\cdot t=\lambda t.
\]
The induced brackets are $[x,y]_{\cdot}=y$, $[y,z]_{\cdot}=\mu y$, $[y,t]_{\cdot}=-\lambda y$, the other three are zero. Their left multiplications vanish. The only possibly nonzero commutator of left multiplications is $[\mathcal{L}_z,\mathcal{L}_t]$, which is zero by Eq.\eqref{comm}. Thus this is post-Lie and $\mathcal{L}_t\ne0$.
\end{example}

\section{Classification of post-Lie products on \texorpdfstring{$\g$}{d4}}\label{sec:classification}
The classification proceeds in two steps. First, we determine the $\Aut(\g)$-orbits of the central column $p_{t}$ and fix a normal form for each orbit. Then, for each normal form, we solve the system \eqref{post-lie product x,y}--\eqref{post-lie product z,t} and quotient the solution set by the stabilizer of that normal form.

All parameters below belong to $\mathbb C$, unless another range is specified. For the normalizations used below, put
\begin{equation}\label{eq:projective-pairs}
\mathcal R=\{(0,0),(0,1)\}\ \cup\ \{(1,\rho):\rho\in\mathbb C\}.
\end{equation}
Thus $\mathcal R$ contains exactly one representative of each orbit of simultaneous multiplication of two coordinates by a nonzero scalar.
\subsection{Classification when the central left multiplication is nonzero}
By Eq.\eqref{eq:conjugation} and the relation $\varphi(t)=de\,t$ for $\varphi=\varphi_{a,b,c,d,e}\in G^{+}$, then we have
\begin{equation}\label{eq:action-t-plus}
(T_\varphi \mathcal{L})_t=\varphi^{-1}\mathcal{L}_{\varphi(t)}\varphi = de\,\varphi^{-1}\mathcal{L}_t\varphi = D\bigl(de\,\alpha_{t},\; de\,\beta_{t},\; \gamma_{t}+\beta_{t}(ab+c),\; d(\delta_{t}-\alpha_{t} b),\; e(\varepsilon_{t}+a(\alpha_{t}-\beta_{t}))\bigr),
\end{equation}
while Eq.\eqref{eq:swapfull} gives
\begin{equation}\label{eq:action-t-minus}
(T_s\mathcal{L})_t=D(\alpha_{t}-\beta_{t},\;-\beta_{t},\;-\gamma_{t},\;\varepsilon_{t},\;\delta_{t}).
\end{equation}

Suppose $(\alpha_{t},\beta_{t})\neq(0,0)$, and put $\rho=\frac{\beta_{t}}{\alpha_{t}}\in \C$ if $\alpha_{t}\neq0$ and $\rho=\infty\in \mathbb{P}^{1}(\mathbb{C})$ if $\alpha_{t}=0$ (then $\beta_{t}\neq0$).  Equation \eqref{eq:action-t-plus} shows that every $\varphi\in G^{+}$ multiplies the pair $(\alpha_{t},\beta_{t})$ by the non-zero scalar $de$, hence $\rho$ is fixed by $G^{+}$.  Equation \eqref{eq:action-t-minus} shows that $T_s$ sends $(\alpha_{t},\beta_{t})$ to $(\alpha_{t}-\beta_{t},-\beta_{t})$, hence $\rho$ to $\tau(\rho)=\frac{\rho}{\rho-1}$, with the projective conventions $\tau(1)=\infty$ and $\tau(\infty)=1$.  The M\"obius transformation $\tau$ has order two, its fixed points are $0$ and $2$, and it interchanges $1$ and $\infty$.

\begin{proposition}\label{prop:normal-forms}
Let $\mathcal{L}$ be a post-Lie product on $\g$ with $\mathcal{L}_t\neq0$.  Then $\mathcal{L}$ is isomorphic to a product whose central column is either
\begin{equation*}
  S_r=D(1,r,0,0,0),\quad(r\in\C) \quad \text{or} \quad Q=D(0,0,0,1,0).
\end{equation*}
The column $S_r$ is semisimple and $Q$ is nilpotent, so the two alternatives are mutually exclusive.  Moreover, the central columns $S_r$ and $S_{r'}$ lie in the same orbit under the induced action on central columns if and only if $r'=r$ or $r'=\tau(r)$ in $\mathbb{P}^{1}(\mathbb{C})$. In particular the projective point $\infty$ is represented by $S_1$.
\end{proposition}

\begin{proof}
Write the central column as $p_t=(\alpha_t,\beta_t,\gamma_t,\delta_t,\varepsilon_t)$ and assume $\mathcal{L}_t\neq 0$. We claim:
\begin{itemize}
\item[\textup{(i)}] if $\alpha_t=\beta_t=0$, then $\gamma_t=0$ and $\delta_t\varepsilon_t=0$;
\item[\textup{(ii)}] if $\alpha_t=0$ and $\beta_t\neq0$, then $\delta_t=0$;
\item[\textup{(iii)}] if $\alpha_t=\beta_t\neq0$, then $\varepsilon_t=0$;
\item[\textup{(iv)}] if $\beta_t=0$ and $\alpha_t\neq0$, then $\gamma_t=0$.
\end{itemize}
(ii) and (iii) follow directly from the second equations in Eq.\eqref{post-lie product y,t} and Eq.\eqref{post-lie product z,t}, respectively. For (iv), assume $\beta_t=0\neq\alpha_t$, then the third equations in Eq.\eqref{post-lie product y,t} and Eq.\eqref{post-lie product z,t} gives $\gamma_y=\frac{\gamma_t\delta_t}{\alpha_t}$ and $\gamma_z=-\frac{\gamma_t\varepsilon_t}{\alpha_t}$. Since $\beta_t=0$, substituting the two displayed expressions in Eq.\eqref{post-lie product x,t} yields $\gamma_t^2=\gamma_z\delta_t+\gamma_y\varepsilon_t=-\frac{\gamma_t\varepsilon_t\delta_t}{\alpha_t}+\frac{\gamma_t\delta_t\varepsilon_t}{\alpha_t}=0$, hence $\gamma_t=0$. For (i), assume $\alpha_t=\beta_t=0$, then the third equations in Eq.\eqref{post-lie product y,t}, Eq.\eqref{post-lie product z,t} and Eq.\eqref{post-lie product x,t} gives $\gamma_t\delta_t=0$, $\gamma_t\varepsilon_t=0$ and $\gamma_t^2=\gamma_z\delta_t+\gamma_y\varepsilon_t$. If $\gamma_t\neq0$, then $\delta_t=\varepsilon_t=0$ and the last identity yields $\gamma_t^2=0$, a contradiction, hence $\gamma_t=0$. Suppose now, for a contradiction, that $\delta_t\neq0$ and $\varepsilon_t\neq0$. The fifth equation in Eq.\eqref{post-lie product y,t} gives $\alpha_y=\delta_t$, inserting this in the fourth equation in Eq.\eqref{post-lie product y,t}, which under
$\alpha_t=\beta_t=0$ yields $\beta_y=2\delta_t$. Symmetrically, the fifth equation in Eq.\eqref{post-lie product z,t} gives $\alpha_z=\varepsilon_t$, inserting this in the fourth equation in Eq.\eqref{post-lie product z,t} yields $\beta_z=2\varepsilon_t$. Finally, under $\alpha_t=\beta_t=0$ the first equation in Eq.\eqref{post-lie product x,t} becomes $ -\alpha_z\delta_t-\alpha_y\varepsilon_t =-\varepsilon_t\delta_t-\delta_t\varepsilon_t =-2\delta_t\varepsilon_t=0$, which is in contradiction with $\delta_t\neq0,\varepsilon_t\neq0$.

According to Proposition \ref{prop:action}(i), since the action $T$ preserves $\mathcal{P}$, it suffices to exhibit, in each of the five exhaustive cases on $(\alpha_t,\beta_t)$, an automorphism $\varphi$ with $(T_\varphi\mathcal{L})_t$ in normal form.

\emph{Case 1: $\beta_t\neq0$ and $\alpha_t\notin\{0,\beta_t\}$.} Choose $b=\frac{\delta_t}{\alpha_t}$, $a=-\frac{\varepsilon_t}{\alpha_t-\beta_t}$, $c=-ab-\frac{\gamma_t}{\beta_t}$ and $de=\frac{1}{\alpha_t}$, then we have $(T_\varphi\mathcal{L})_t=S_{r}, r=\frac{\beta_t}{\alpha_t}\in \C$.

\emph{Case 2: $\beta_t\neq0$ and $\alpha_t=\beta_t$.} By \textup{(iii)}, choose $a=0$, $b=\frac{\delta_t}{\alpha_t}$, $c=-\frac{\gamma_t}{\beta_t}$ and $de=\frac{1}{\alpha_t}$, then we have $(T_\varphi\mathcal{L})_t=S_1$.

\emph{Case 3: $\beta_t\neq0$ and $\alpha_t=0$.} By \textup{(ii)}, choose $b=0$, $a=\frac{\varepsilon_t}{\beta_t}$, $c=-\frac{\gamma_t}{\beta_t}$ and $de=1$, then we have $(T_\varphi\mathcal{L})_t=D(0,\beta_t,0,0,0)$, and Eq.\eqref{eq:action-t-minus} followed by a scaling with $de=-\frac{1}{\beta_t}$ gives $(T_\varphi\mathcal{L})_t=S_1$.

\emph{Case 4: $\beta_t=0$ and $\alpha_t\neq0$.} By \textup{(iv)}, choose $b=\frac{\delta_t}{\alpha_t}$, $a=-\frac{\varepsilon_t}{\alpha_t}$ and $de=\frac{1}{\alpha_t}$, then we have $(T_\varphi\mathcal{L})_t=S_0$.

\emph{Case 5: $\alpha_t=\beta_t=0$.} By \textup{(i)}, we have $\gamma_t=0$ and $\delta_t\varepsilon_t=0$. If $\delta_t\neq0$, a scaling with $d=\frac{1}{\delta_t}$, $e=1$ gives $(T_\varphi\mathcal{L})_t=Q$. If $\delta_t=0$, then $\varepsilon_t\neq0$ because $\mathcal{L}_{t}\neq0$, apply Eq.\eqref{eq:action-t-minus} first and then scale with $d=\frac{1}{\varepsilon_t}$ obtains $Q$.

By Proposition \ref{prop:action}\textup{(iii)}, $\mathcal{L}$ is isomorphic to a product whose central column is $Q$ or $S_r$ for some $r\in\mathbb{C}$.

The matrix of $S_r=D(1,r,0,0,0)$ in the basis $(x,y,z,t)$ is diagonal with diagonal $(0,\,r-1,\,1,\,r)$, hence $S_r$ is semisimple, and since $1$ is an eigenvalue it is not nilpotent.  On the other hand $Q=D(0,0,0,1,0)$ acts by $Q(x)=-z$, $Q(y)=t$, $Q(z)=Q(t)=0$, thus $Q^2=0$ and $Q\neq0$, which means $Q$ is nilpotent, in particular not semisimple.  If $\mathcal{L}'=T_\varphi\mathcal{L}$ and $\varphi(t)=\lambda t$, then by the central columns satisfy $\mathcal{L}'_t=\lambda\varphi^{-1}\mathcal{L}_t\varphi$, a scalar multiple of a conjugate of an endomorphism is nilpotent (respectively semisimple) if and only if the endomorphism itself is.  Consequently no product with central column $S_r$ is isomorphic to one with central column $Q$.

By Eq.~\eqref{eq:action-t-plus}, $G^+$ fixes the class $[\alpha_t:\beta_t]\in\mathbb{P}^1(\mathbb{C})$, i.e.\ the ratio $\rho=\frac{\beta_t}{\alpha_t}$ (with $\rho=\infty$ if $\alpha_t=0$. Recall $(\alpha_t,\beta_t)\neq(0,0)$, thus $\rho$ is well defined). By Eq.~\eqref{eq:action-t-minus}, $T_s$ sends $\rho$ to $\tau(\rho)=\frac{\rho}{\rho-1}$, with $\tau(1)=\infty$ and $\tau(\infty)=1$. $\tau$ is an involution with fixed points $0$ and $2$. By Proposition \ref{prop:action}, isomorphic products in $\mathcal{P}$ are related by $\mathcal{L}'=T_\varphi\mathcal{L}$ with $\varphi\in\mathrm{Aut}(\mathfrak{d}_4)$. Since $\mathrm{Aut}(\mathfrak{d}_4)=G^+\dot\cup sG^+$ and $T_\varphi(T_\psi\mathcal{L})=T_{\psi\varphi}\mathcal{L}$, such a $\varphi$ acts on $[\alpha_t:\beta_t]$ either trivially or by $\tau$, hence along any isomorphism the class stays in its $\tau$-orbit $\{[\alpha_t:\beta_t],\ \tau[\alpha_t:\beta_t]\}$. In particular, if 
$\mathcal{L}$ and $\mathcal{L}'$ have central columns $S_r$ and $S_{r'}$, then $[1:r']\in\{[1:r],\ \tau[1:r]\}$, i.e.\ $r'=r$ or $r'=\tau(r)$. Conversely, Eq.~\eqref{eq:action-t-minus} sends $S_r=D(1,r,0,0,0)$ to $D(1-r,-r,0,0,0)$, and a scaling in $G^+$ with $de=\frac{1}{1-r}$ sends the latter to $S_{\frac{r}{r-1}}=S_{\tau(r)}$ for $r\neq1$. Both moves are isomorphisms by Proposition \ref{prop:action}. For $r=1$, Eq.~\eqref{eq:action-t-minus} sends $S_1=D(1,1,0,0,0)$ to $D(0,-1,0,0,0)$, a representative of the point $\infty=[0:1]$. Conversely, every central column $D(0,\beta_t,0,0,0)$ with $\beta_t\neq0$ is carried to $S_1$ by an element of $sG^+$, as in Case 3. Thus the orbits of central columns with $(\alpha_t,\beta_t)\neq(0,0)$ are exactly the $\tau$-orbits in $\mathbb{P}^1(\mathbb{C})$: the fixed points $\{0\}$, $\{2\}$, the pairs $\{r,\,\frac{r}{r-1}\}$ for $r\notin\{0,1\}$, and $\{1,\infty\}$ represented by $S_1$.
\end{proof}

\begin{lemma}\label{lemma of stabilizer}
Let $S_r=D(1,r,0,0,0)$ with $r\in\mathbb C$ and $Q=D(0,0,0,1,0)$. Then we have:
\begin{enumerate}
\item[(i)] If $r\notin\{0,1,2\}$, then $\{\varphi\in G^+:(T_\varphi\mathcal L)_t=S_r\ \text{for one (hence every) product}\ \mathcal L\ \text{with}\ \mathcal{L}_t=S_r\}=\{\varphi_{0,0,0,d,e}:de=1\}$. Moreover, if $\varphi\in sG^+$ and $(T_\varphi\mathcal L)_t=D(1,r',0,0,0)$ for a product with $\mathcal{L}_t=S_r$, then $r'=\tau(r)=\frac{r}{r-1}$.
\item[(ii)] $\{\varphi\in G^+:(T_\varphi\mathcal L)_t=S_0\}=\{\varphi_{0,0,c,d,e}:de=1\}$, and $T_s$ sends $S_0$ to itself.
\item[(iii)] $\{\varphi\in G^+:(T_\varphi\mathcal L)_t=S_1\}=\{\varphi_{a,0,0,d,e}:de=1\}$. Moreover, for every $\varphi\in sG^+$, $(T_\varphi\mathcal L)_t\notin\{S_r:r\in\mathbb C\}\ \text{if }\mathcal L_t=\lambda S_1$, where $\lambda\in\mathbb C^{*}$.
\item[(iv)] $\{\varphi\in G^+:(T_\varphi\mathcal L)_t=S_2\}=\{\varphi_{0,0,0,d,e}:de=1\}$, and $T_s$ sends $S_2$ to $-S_2$. Hence every element of $\{s\circ\varphi_{0,0,0,d,e}:de=-1\}$ stabilizes the column type.
\item[(v)] $\{\varphi\in G^+:(T_\varphi\mathcal L)_t=Q\}=\{\varphi_{a,b,c,1,e}:e\ne0\}$, and $T_s$ sends $Q$ to $D(0,0,0,0,1)$.
\end{enumerate}
\end{lemma}

\begin{proof}
All assertions follow by substituting the respective central column into Eq.\eqref{eq:action-t-plus} and Eq.\eqref{eq:action-t-minus} and equating parameters. For instance, for $L_t=S_r$, Eq.\eqref{eq:action-t-plus} gives
\begin{equation}\label{eq:action-varphi-t}
  (T_\varphi\mathcal L)_t=D\bigl(de,\ de\,r,\ r(ab+c),\ -db,\ e\,a(1-r)\bigr),
\end{equation}
which equals $D(1,r,0,0,0)$ if and only if $de=1$, $r(ab+c)=0$, $db=0$ and $e\,a(1-r)=0$. For $r\notin\{0,1,2\}$ this means $a=b=c=0$, $de=1$. Furthermore, by Eq.\eqref{eq:action-t-minus} we have
\begin{equation}\label{eq:action-s-varphi}
  (T_{\varphi s}\mathcal L)_t=T_s\bigl((T_\varphi\mathcal L)_t\bigr)=D\bigl(de(1-r),\,-de\,r,\,-r(ab+c),\,e\,a(1-r),\,-db\bigr).
\end{equation}
Its first two parameters are proportional to $(1-r,-r)$, so equality with $D(1,r',0,0,0)$ forces $a=b=c=0$, $de=(1-r)^{-1}$ and $r'=-\frac{r}{1-r}=\tau(r)$. The remaining items are analogous. For $\mathcal{L}_t=Q$ one uses that $(T_\varphi\mathcal L)_t=D(0,0,0,d,0)$ by Eq.\eqref{eq:action-t-plus}, forcing $d=1$, while by Eq.\eqref{eq:action-t-minus} $T_sQ=D(0,0,0,0,1)$.
\end{proof}

\begin{lemma}
Let $\mathcal L$ be a product whose central column is $S_1=(1,1,0,0,0)$ and whose columns satisfy
\[
p_x=(\alpha_x,0,0,0,\varepsilon_x),\qquad p_y=(\alpha_y,0,0,0,\varepsilon_y),\qquad p_z=(\alpha_z,\alpha_z,\gamma_z,\delta_z,0).
\]
Then the element $\varphi=\varphi_{a,0,0,d,\frac{1}{d}}$ of the column stabilizer acts by
\begin{equation}\label{eq:S1action}
\begin{split}
(T_\varphi\mathcal L)_x &=D\Bigl(\alpha_x+a\,\alpha_y,\ 0,\ 0,\ 0,\ \frac{\varepsilon_x+a(\varepsilon_y+\alpha_x)+a^2\alpha_y}{d}\Bigr), \\
(T_\varphi\mathcal L)_y &=D\bigl(d\,\alpha_y,\ 0,\ 0,\ 0,\ \varepsilon_y+a\,\alpha_y\bigr),\\
(T_\varphi\mathcal L)_z &=D\Bigl(\frac{\alpha_z-a}{d},\ \frac{\alpha_z-a}{d},\ \frac{\gamma_z}{d},\ \delta_z,\ 0\Bigr).
\end{split}
\end{equation}
\end{lemma}

\begin{proof}
Since $\varphi(x)=x+ay$, $\varphi(y)=dy$, $\varphi(z)=e(z-at)$, $\varphi(t)=t$, thus $\mathcal{L}_{\varphi(x)}=\mathcal{L}_x+a\mathcal{L}_y$, $\mathcal{L}_{\varphi(y)}=d\,\mathcal{L}_y$, $\mathcal{L}_{\varphi(z)}=e(\mathcal{L}_z-a\mathcal{L}_t)$ and $\mathcal{L}_{\varphi(t)}=\mathcal{L}_t$. Moreover, for $b=c=0$ the conjugation rule following from Eq.\eqref{eq:conjugation} gives
\[
\varphi^{-1}D(\alpha,\beta,\gamma,\delta,\varepsilon)\,\varphi
=D\Bigl(\alpha,\ \beta,\ \frac{\gamma}{de},\ \frac{\delta}{e},\
\frac{\varepsilon+a(\alpha-\beta)}{d}\Bigr).
\]
Combining the two displays obtains Eq.\eqref{eq:S1action}.
\end{proof}

\begin{theorem}\label{thm:32}
Every post-Lie product on $\mathfrak d_4$ with $\mathcal{L}_t\ne0$ is isomorphic to exactly one of the following representatives. 
\begin{itemize}
\item[\rm(A)] If $p_t=S_{r}$, where $r\in\mathbb C\setminus\{0,1,2\}$, then tuples $(p_x,p_y,p_z,p_t)$ is:
\[
\bigl((\alpha_x,0,0,0,0),\ \mathbf{0},\ (0,0,0,1,0),\ (1,r,0,0,0)\bigr), \quad \alpha_x\in\mathbb C.
\]
\item[\rm(B)] If $p_t=S_{0}$, then tuples $(p_x,p_y,p_z,p_t)$ is:
\[
\bigl((0,0,\mu,0,0),\ \mathbf{0},\ (0,0,0,1,0),\ (1,0,0,0,0)\bigr), \quad \mu\in\mathbb C.
\]
\item[\rm(C)] If $p_t=S_{1}$, then tuples $(p_x,p_y,p_z,p_t)$ is one of
\[
\begin{array}{lll}
\mathrm{C_1}\colon & \bigl((1,0,0,0,0),\ (1,0,0,0,0),\ (0,0,0,1,0),\ (1,1,0,0,0)\bigr);\\[0.4ex]
\mathrm{C_2}\colon & \bigl((1,0,0,0,0),\ (1,0,0,0,0),\ (-1,-1,0,0,0),\ (1,1,0,0,0)\bigr);\\[0.4ex]
\mathrm{C_3}\colon & \bigl((\alpha_x,0,0,0,0),\ (0,0,0,0,\zeta-1),\ (0,0,0,\zeta,0),\ (1,1,0,0,0)\bigr), \quad \alpha_x\in\mathbb C,\ \zeta\in\{0,1\};\\[0.4ex]
\mathrm{C_4}\colon & \bigl((1-\zeta,0,0,0,1),\ (0,0,0,0,\zeta-1),\ (0,0,1,\zeta,0),\ (1,1,0,0,0)\bigr), \quad \zeta\in\{0,1\}.
\end{array}
\]
\item[\rm(D)] If $p_t=S_{2}$, then tuples $(p_x,p_y,p_z,p_t)$ is one of
\[
\begin{array}{lll}
\mathrm{D_1}\colon & \bigl((\alpha_x,0,0,0,0),\ \mathbf{0},\ (0,0,0,1,0),\ (1,2,0,0,0)\bigr),\quad \alpha_x\in\mathbb C;\\[0.4ex]
\mathrm{D_2}\colon & \bigl((1,0,0,0,0),\ (0,0,0,1,0),\ (0,0,0,1,0),\ (1,2,0,0,0)\bigr);\\[0.4ex]
\mathrm{D_3}\colon & \bigl(\mathbf{0},\ \mathbf{0},\ (0,0,0,1,1),\ (1,2,0,0,0)\bigr);\\[0.4ex]
\mathrm{D_4}\colon & \bigl((\frac{1}{2},0,0,0,0),\ (0,0,0,\frac{1}{2},-\frac{1}{2}),\ (0,0,0,\frac{1}{2},\frac{1}{2}),\ (1,2,0,0,0)\bigr).
\end{array}
\]
\item[\rm(E)] If $p_t=Q$, then tuples $(p_x,p_y,p_z,p_t)$ is one of
\[
\begin{array}{ll}
\mathrm E_1\colon &\bigl((\alpha_x,\alpha_x-1,0,0,0),\ (\alpha_y,\alpha_y+1,0,0,0),\ (0,0,0,1,0),\ Q\bigr),\quad \alpha_x,\alpha_y\in\mathbb C,\quad(\alpha_x,\alpha_y)\ne(1,-1);\\[0.6ex]
\mathrm E_2\colon &\bigl((1,0,\gamma_x,0,0),\ (-1,0,0,\delta_y,0),\ (0,0,0,1,0),\ Q\bigr), \quad (\gamma_x,\delta_y)\in \mathcal{R}.
\end{array}
\]
\end{itemize}
\end{theorem}

\begin{proof}
By Proposition \ref{prop:normal-forms}, every product with $\mathcal{L}_t\ne0$ is isomorphic to a product whose central column is $Q$ or $S_r$ for some $r\in\mathbb C$. The column $S_r$ is semisimple with eigenvalues $0,\,r-1,\,1,\,r$, whereas $Q$ is nilpotent with $Q^2=0\ne Q$. Hence the two alternatives are mutually exclusive, and a product with central column $S_r$ can be isomorphic to one with central column $S_{r'}$ only if $r'=r$ or $r'=\tau(r)$. Since the $\tau$-orbits $\{0\}$, $\{1,\infty\}$, $\{2\}$ and $\{r,\tau(r)\}$ ($r\notin\{0,1,2\}$) in $\mathbb P^1(\mathbb C)$ are pairwise disjoint, it suffices to classify, for each normal form 
$\nu\in\{S_r\ (r\notin \{0,1,2\}),\ S_0,\ S_1,\ S_2,\ Q\}$, the solutions of Eq.\eqref{left post-Lie product eq2'} whose central column is exactly $\nu$, modulo the corresponding stabilizer.

\emph{Case 1: $p_t=S_r$ with $r\in\mathbb C\setminus\{0,1,2\}$.}

Substituting $p_t=(1,r,0,0,0)$ into Eqs.\eqref{post-lie product x,y}--\eqref{post-lie product z,t}, the equations of the pairs $(x,t)$, $(y,t)$ and $(z,t)$ give $\alpha_y=\beta_y=\gamma_y=\delta_y=\alpha_z=\beta_z=\gamma_z=\varepsilon_z=\beta_x=\gamma_x=\delta_x=\varepsilon_x=0$, thus we have
\[
p_x=(\alpha_x,0,0,0,0) \qquad p_y=(0,0,0,0,\varepsilon_y),\qquad p_z=(0,0,0,\delta_z,0).
\]
The remaining pairs give $\varepsilon_y(\varepsilon_y+1)=0, \delta_z=1+\varepsilon_y$, and no condition on $\alpha_x$. Write $\mathcal{A}(r,\alpha_x,j)$ for the tuples $\bigl((\alpha_x,0,0,0,0),\ (0,0,0,0,j),\ (0,0,0,1+j,0),\ (1,r,0,0,0)\bigr)$, hence the solutions are exactly the tuples $\mathcal{A}(r,\alpha_x,j)$ with $\alpha_x\in\mathbb C$ and $j=\varepsilon_y\in\{0,-1\}$.

By Lemma \ref{lemma of stabilizer}(i) the stabilizer of the column within $G^+$ is $\{\varphi_{0,0,0,d,e}:de=1\}$, and for such $\varphi$ one has $\varphi(x)=x$, $\varphi(y)=dy$, $\varphi(z)=e(z-at)$, $\varphi(t)=t$, so that $(T_\varphi\mathcal L)_x=D(\alpha_x,0,0,0,0),(T_\varphi\mathcal L)_y=D(0,0,0,0,\varepsilon_y),(T_\varphi\mathcal L)_z=D(0,0,0,\delta_z,0)$, which means the stabilizer fixes every $\mathcal{A}(r,\alpha_x,j)$.

Finally, let $\psi=\varphi_{0,0,0,d,e}$ and $\varphi=\psi\circ s$ with $de=(1-r)^{-1}$. By \eqref{eq:action-s-varphi} the central column of the image is $S_{\tau(r)}$, and a direct computation with Eq.\eqref{eq:transport} gives
\begin{equation}\label{eq:taurel}
T_{\varphi}\,\mathcal{A}(r,\alpha_x,j)=\mathcal{A}\Bigl(\frac{r}{r-1},\,\alpha_x,\,-1-j\Bigr).
\end{equation}
Since $\tau(r)\notin\{0,1,2\}$ whenever $r\notin\{0,1,2\}$, it follows that every solution is isomorphic to some $\mathcal{A}(r_0,a_0,0)$. And $\mathcal{A}(r,\alpha_x,0)$ is isomorphic to $\mathcal{A}(r',\alpha_x',0)$ only for $r'=r$ and $\alpha_x'=\alpha_x$. Indeed, if $\varphi\in G^+$, then Eq.\eqref{eq:action-varphi-t} forces $\varphi\in\{\varphi_{0,0,0,d,e}:de=1\}$, which fixes $\mathcal{A}(r,\alpha_x,0)$. If $\varphi\in sG^+$, Eq.\eqref{eq:taurel} changes $j=0$ to $j=-1$, so its image cannot be a representative with $j=0$, even when the target central column is $S_{\tau(r)}$. Therefore the solutions with $p_t=S_r$, $r\notin\{0,1,2\}$, form exactly the family (A), with pairwise non-isomorphic representatives.

\emph{Case 2: $p_t=S_0$.}

Substituting $p_t=(1,0,0,0,0)$ into Eqs.\eqref{post-lie product x,y}--\eqref{post-lie product z,t}, the equations of the pairs $(x,t)$, $(y,t)$ and $(z,t)$ give $\alpha_y=\beta_y=\gamma_y=\delta_y=\alpha_z=\beta_z=\gamma_z=\varepsilon_z=\beta_x=\delta_x=\varepsilon_x=0$, then we have
\[
p_x=(\alpha_x,0,\gamma_x,0,0),\qquad p_y=(0,0,0,0,\varepsilon_y), \qquad p_z=(0,0,0,\delta_z,0),
\]
 the remaining pairs give $\varepsilon_y(\varepsilon_y+1)=0,\delta_z=\varepsilon_y+1$ and no condition on $(\alpha_x,\gamma_x)$. Hence the solutions are
  \[
  \mathcal{B}(\alpha_x,\gamma_x,j)=\bigl((\alpha_x,0,\gamma_x,0,0),\ (0,0,0,0,j),\ (0,0,0,1+j,0),\ S_0\bigr) ,\qquad j=\varepsilon_y\in\{0,-1\}.
  \]

By Lemma \ref{lemma of stabilizer}(ii) the stabilizer of the column is the union of $\{\varphi_{0,0,c,d,\frac{1}{d}}\}$ and $\{s\circ\varphi_{0,0,c,d,\frac{1}{d}}\}$, and a direct computation gives
\[
(T_{\varphi_{0,0,c,d,\frac{1}{d}}}\mathcal L)_x=D(\alpha_x+c,\,0,\,\gamma_x,\,0,\,0), \qquad (T_{s\circ\varphi_{0,0,c,d,\frac{1}{d}}}\mathcal L)_x =D(\alpha_x+c,\,0,\,-\gamma_x,\,0,\,0),
\]
while the $y$- and $z$-columns are fixed by the $G^+$-part and are mapped by the $s$-part according to $j\mapsto-1-j$. Hence on the invariants $(\gamma_x,j)$ the group acts by $(\gamma_x,j)\mapsto(\gamma_x,j)$ and $(\gamma_x,j)\mapsto(-\gamma_x,-1-j)$, while $\alpha_x$ is vanished by taking $c=-\alpha_x$. Each orbit therefore meets the slice $\{(\alpha_x,j)=(0,0)\}$ in exactly one point: at $\gamma_x$ if $j=0$ and at $-\gamma_x$ if $j=-1$. This point is the representative (B) with parameter $\mu=\gamma_x$ (respectively $\mu=-\gamma_x$), and the representatives for distinct $\mu$ are pairwise non-isomorphic because they are pairwise distinct tuples each meeting the slice exactly once.

\emph{Case 3: $p_t=S_1$.}

Substituting $p_t=(1,1,0,0,0)$ into Eqs.\eqref{post-lie product x,y}--\eqref{post-lie product z,t}, the equations of the pairs $(x,t)$, $(y,t)$ and $(z,t)$ give $\beta_y=\gamma_y=\delta_y=\varepsilon_z=\beta_x=\gamma_x=\delta_x=0$ and $\alpha_z=\beta_z$, then we have
\begin{equation}\label{eq:S1-px-py-pz}
  p_x=(\alpha_x,0,0,0,\varepsilon_x),\qquad p_y=(\alpha_y,0,0,0,\varepsilon_y), \qquad p_z=(\alpha_z,\alpha_z,\gamma_z,\delta_z,0),
\end{equation}
the remaining pairs give
\begin{align}
&\alpha_y(\varepsilon_y+1-\alpha_x)=0, \label{eq:R1}\\
&\varepsilon_y(\varepsilon_y+1)=\alpha_y\,\varepsilon_x, \label{eq:R2}\\
&\gamma_z+\alpha_z(1-\alpha_x-\delta_z)=\varepsilon_x, \label{eq:R3}\\
&\gamma_z(\alpha_x+\delta_z-1)=0, \label{eq:R4}\\
&\delta_z(1-\delta_z)=0, \label{eq:R5}\\
&1+\varepsilon_y+\alpha_y\,\alpha_z=\delta_z, \label{eq:R6}\\
&\alpha_y\,\gamma_z=0. \label{eq:R7}
\end{align}

Suppose first that $\alpha_y\neq0$. Then Eqs.\eqref{eq:R7},\eqref{eq:R1} and \eqref{eq:R2} give $\gamma_z=0,\alpha_x=\varepsilon_y+1$ and $\varepsilon_x=\frac{\varepsilon_y(\varepsilon_y+1)}{\alpha_y}$. Setting $w=\alpha_y\,\alpha_z$, Eqs.\eqref{eq:R3} and \eqref{eq:R6} give $(w+\varepsilon_y)(w+\varepsilon_y+1)=0$. Thus either $w=-\varepsilon_y$, i.e.\ $\delta_z=1$ and $\alpha_z=-\frac{\varepsilon_y}{\alpha_y}$, or $w=-1-\varepsilon_y$, i.e.\ $\delta_z=0$ and $\alpha_z=-\frac{1+\varepsilon_y}{\alpha_y}$, with $\alpha_y\neq0$ and $\varepsilon_y\in\mathbb{C}$ arbitrary. This yields the two families
\begin{align}
\text{(I)}\quad&\Bigl(\bigl(\varepsilon_y+1,0,0,0,\tfrac{\varepsilon_y(\varepsilon_y+1)} {\alpha_y}\bigr),\ (\alpha_y,0,0,0,\varepsilon_y),\ \bigl(-\tfrac{\varepsilon_y}{\alpha_y},-\tfrac{\varepsilon_y}{\alpha_y},0,1,0\bigr),\ S_1\Bigr), \qquad \varepsilon_y\in\mathbb{C},\alpha_y\in\mathbb{C}^{*} \label{eq:famI}\\
\text{(II)}\quad&\Bigl(\bigl(\varepsilon_y+1,0,0,0,\tfrac{\varepsilon_y(\varepsilon_y+1)} {\alpha_y}\bigr),\ (\alpha_y,0,0,0,\varepsilon_y),\ \bigl(-\tfrac{1+\varepsilon_y}{\alpha_y},-\tfrac{1+\varepsilon_y}{\alpha_y},0,0,0\bigr),\ S_1\Bigr), \qquad \varepsilon_y\in\mathbb{C},\alpha_y\in\mathbb{C}^{*}. \label{eq:famII}
\end{align}

Suppose now that $\alpha_y=0$. Then Eq.\eqref{eq:R2} gives $\varepsilon_y(\varepsilon_y+1)=0$, Eqs.\eqref{eq:R5} and \eqref{eq:R6} give $\delta_z=1+\varepsilon_y\in\{0,1\}$.

If $\varepsilon_y=-1$ (so that $\delta_z=0$), then Eqs.\eqref{eq:R3} and \eqref{eq:R4} give $\varepsilon_x=\gamma_z+\alpha_z(1-\alpha_x)$ and $\gamma_z(\alpha_x-1)=0$. Hence either $\gamma_z=0$ or $\alpha_x=1$, if $\gamma_z=0$, then we have the family
\begin{equation}
\text{(III)}\quad\Bigl(\bigl(\alpha_x,0,0,0,\alpha_z(1-\alpha_x)\bigr),\ (0,0,0,0,-1),\ (\alpha_z,\alpha_z,0,0,0),\ S_1\Bigr), \qquad \alpha_x,\alpha_z\in\mathbb{C}, \label{eq:famIII}
\end{equation}
if $\alpha_x=1$, then we have the family
\begin{equation}
\text{(IV)}\quad\Bigl((1,0,0,0,\gamma_z),\ (0,0,0,0,-1),\ (\alpha_z,\alpha_z,\gamma_z,0,0),\ S_1\Bigr), \qquad \gamma_z,\alpha_z\in\mathbb{C}. \label{eq:famIV}
\end{equation}

If $\varepsilon_y=0$ (so that $\delta_z=1$), then Eqs.\eqref{eq:R3} and \eqref{eq:R4} give $\varepsilon_x=\gamma_z-\alpha_x\,\alpha_z$ and $\gamma_z\,\alpha_x=0$. Hence either $\gamma_z=0$, giving
\begin{equation}
\text{(V)}\quad\Bigl(\bigl(\alpha_x,0,0,0,-\alpha_x\,\alpha_z\bigr),\ \mathbf{0},\ (\alpha_z,\alpha_z,0,1,0),\ S_1\Bigr), \qquad \alpha_x,\alpha_z\in\mathbb{C},
\label{eq:famV}
\end{equation}
or $\alpha_x=0$, giving
\begin{equation}
\text{(VI)}\quad\Bigl((0,0,0,0,\gamma_z),\ \mathbf{0},\ (\alpha_z,\alpha_z,\gamma_z,1,0),\ S_1\Bigr), \qquad \gamma_z,\alpha_z\in\mathbb{C}. \label{eq:famVI}
\end{equation}
Families \eqref{eq:famI}--\eqref{eq:famVI} exhaust the solutions with central column $S_1$.

By Lemma \ref{lemma of stabilizer}(iii) two products with central column exactly $S_1$ are isomorphic if and only if they are related by an element of $\{\varphi_{a,0,0,d,\frac{1}{d}}\}$, and the action on such products is given by Eq.\eqref{eq:S1action}. Written out in the parameters of Eq.\eqref{eq:S1-px-py-pz}, giving
\[
\alpha_y'=d\,\alpha_y,\quad \varepsilon_y'=\varepsilon_y+a\,\alpha_y,\quad \alpha_x'=\alpha_x+a\,\alpha_y,\quad \varepsilon_x'=\frac{\varepsilon_x+a(\varepsilon_y+\alpha_x)+a^2\alpha_y}{d},\quad \alpha_z'=\frac{\alpha_z-a}{d},\quad \gamma_z'=\frac{\gamma_z}{d},\quad \delta_z'=\delta_z.
\]

We claim that the orbits are represented by $C_1$, $C_2$, $C_3(\zeta,\alpha_x)$ and $C_4(\zeta)$, $\zeta\in\{0,1\}$, where
\[
C_3(\zeta,\alpha_x):=\bigl((\alpha_x,0,0,0,0),\ (0,0,0,0,\zeta-1),\ (0,0,0,\zeta,0),\ (1,1,0,0,0)\bigr),
\]
\[
C_4(\zeta):=\bigl((1-\zeta,0,0,0,1),\ (0,0,0,0,\zeta-1),\ (0,0,1,\zeta,0),\ (1,1,0,0,0)\bigr).
\]

For family \text{(I)} (see Eq.\eqref{eq:famI}), take $d=\frac{1}{\alpha_y}$ and $a=-\frac{\varepsilon_y}{\alpha_y}$ in Eq.\eqref{eq:S1action}. Then we have
\begin{equation*}
  \alpha_y'=1, \quad \varepsilon_y'=0, \quad \alpha_x'=1, \quad \varepsilon_x'=0, \quad \alpha_z'=0,\quad \gamma_z'=0,\quad \delta_z'=1.
\end{equation*}
Therefore the image is exactly $C_1$. The normalizing parameters are unique, since the conditions $\alpha_y'=1$ and $\varepsilon_y'=0$ force $d=\frac{1}{\alpha_y}$ and $a=-\frac{\varepsilon_y}{\alpha_y}$. Similarly, for family \text{(II)} (see Eq.\eqref{eq:famII}), the same choice gives $\alpha_y'=1, \varepsilon_y'=0,\alpha_z'=-1,\delta_z'=0,\alpha_x'=1,\varepsilon_x'=0$, hence the image is exactly $C_2$, again with unique normalizing parameters.

For family \text{(III)} (see Eq.\eqref{eq:famIII}) one has $\alpha_y=0$, thus $\alpha_x$ and $\varepsilon_y=-1$ are invariant under Eq.\eqref{eq:S1action}, while
\[
\kappa:=\frac{\alpha_z-a}{d}\ \text{is arbitrary},\qquad \varepsilon_x'=(1-\alpha_x)\,\kappa,\qquad \gamma_z'=\delta_z'=0.
\]
Taking $a=\alpha_z$, then every orbit meets the slice $\kappa=0$ in exactly the tuple $C_3(0,\alpha_x)$, and the intersection is a single point, since $\kappa=0$ forces $a=\alpha_z$.

For family \text{(IV)} (see Eq.\eqref{eq:famIV}) one has $\alpha_x=1$ and $\alpha_y=0$, hence $\varepsilon_x'=\frac{\gamma_z}{d}=\gamma_z'$ and $\alpha_z'=\frac{\alpha_z-a}{d}$; the first is zero precisely when $\gamma_z=0$. If $\gamma_z\neq0$, take $d=\gamma_z$ and $a=\alpha_z$, the image is
\[
\bigl((1,0,0,0,1),\ (0,0,0,0,-1),\ (0,0,1,0,0),\ (1,1,0,0,0)\bigr),
\]
which is $C_4(0)$, and the normalization is unique. If $\gamma_z=0$, the tuple lies in family \eqref{eq:famIII} with $\alpha_x=1$ and is therefore isomorphic to $C_3(0,1)$.

For family \text{(V)} (see Eq.\eqref{eq:famV}) one has $\alpha_y=\varepsilon_y=0$, thus $\alpha_x$ is invariant, and with $\kappa=\frac{\alpha_z-a}{d}$ arbitrary one has $\varepsilon_x'=-\alpha_x\,\kappa$, the slice $\kappa=0$ meets each orbit exactly once, in $C_3(1,\alpha_x)$.

For family \text{(VI)} (see Eq.\eqref{eq:famVI}) one has $\alpha_x=\varepsilon_y=0$, thus $\varepsilon_x'=\frac{\gamma_z}{d}=\gamma_z'$ and $\alpha_z'=\frac{\alpha_z-a}{d}$. If $\gamma_z\neq0$, take $d=\gamma_z$ and $a=\alpha_z$, the image is
\[
\bigl((0,0,0,0,1),\ \mathbf{0},\ (0,0,1,1,0),\ (1,1,0,0,0)\bigr),
\]
which is $C_4(1)$ with unique normalization. If $\gamma_z=0$, the tuple lies in family \eqref{eq:famV} with $\alpha_x=0$ and is isomorphic to $C_3(1,0)$.

On the stratum $\alpha_y\neq0$ (see families\eqref{eq:famI} and \eqref{eq:famII}), the parameter $\delta_z\in\{0,1\}$ is invariant under Eq.\eqref{eq:S1action} and separates $C_1$ from $C_2$, no orbit of this stratum meets the stratum $\alpha_y=0$ since $\alpha_y'=d\,\alpha_y\neq0$. On the stratum $\alpha_y=0$, $\varepsilon_y\in\{0,-1\}$, $\alpha_x$ and $\delta_z$ are invariant under Eq.\eqref{eq:S1action}, and so is the dichotomy $\gamma_z=0$ versus $\gamma_z\neq0$. On the normal forms, $C_3(\zeta,\alpha_x)$ has $(\gamma_z,\varepsilon_x)=(0,0)$ and invariants $(\alpha_x,\varepsilon_y,\delta_z)=(\alpha_x,\zeta-1,\zeta)$, while $C_4(\zeta)$ has $(\gamma_z,\varepsilon_x)=(1,1)$ and invariants $(\varepsilon_y,\delta_z)=(\zeta-1,\zeta)$. Hence $C_3(\zeta,a)\cong C_3(\zeta,a')$ if and only if $a=a'$. $C_3(0,\cdot)$ and $C_3(1,\cdot)$ are distinguished by $\delta_z$, $C_3$ and $C_4$ by $\gamma_z$, and $C_4(0)$, $C_4(1)$ by $\varepsilon_y$. This proves (C), with pairwise non-isomorphic representatives.

\emph{Case 4: $p_t=S_2$.}

Substituting $p_t=(1,2,0,0,0)$ into Eqs.\eqref{post-lie product x,y}--\eqref{post-lie product z,t}, the equations of the pairs $(x,t)$, $(y,t)$ and $(z,t)$ give $\beta_x=\gamma_x=\delta_x=\varepsilon_x=\alpha_y=\beta_y=\gamma_y=\alpha_z=\beta_z=\gamma_z=0$, thus we have
\begin{equation}\label{eq:S2-px-py-pz}
  p_x=(\alpha_x,0,0,0,0),\qquad p_y=(0,0,0,\delta_y,\varepsilon_y), \qquad p_z=(0,0,0,\delta_z,\varepsilon_z).
\end{equation}
the remaining pairs give
\begin{align}
&\delta_y(1+\varepsilon_y-\alpha_x)=0, \label{eq:S2a}\\
&\delta_y\varepsilon_z+\varepsilon_y(\varepsilon_y+1)=0, \label{eq:S2b}\\
&\varepsilon_z(\alpha_x+\varepsilon_y)=0, \label{eq:S2d}\\
&\delta_z=1+\varepsilon_y. \label{eq:S2e}
\end{align}

If $\varepsilon_z\neq0$, then $\alpha_x=-\varepsilon_y$ and $\delta_y=-\frac{\varepsilon_y(1+\varepsilon_y)}{\varepsilon_z}$. Eq.\eqref{eq:S2a} becomes $\delta_y(1+2\varepsilon_y)=0$, then we have either $\delta_y=0$ with $\varepsilon_y\in\{0,-1\}$ or $\varepsilon_y=-\frac{1}{2}$ with $\delta_y=\tfrac{1}{4\varepsilon_z}$, $\delta_z=\frac{1}{2}$. Suppose $\delta_y=0$ and $\varepsilon_y\in\{0,-1\}$, then we have the two families
\begin{align}
\text{(i)}&\quad\Bigl(\mathbf{0},\ \mathbf{0},\ (0,0,0,1,\varepsilon_z),\ S_2\Bigr), &&\varepsilon_z\in\mathbb{C}^*, \label{eq:famD3}\\
\text{(ii)}&\quad\Bigl((1,0,0,0,0),\ (0,0,0,0,-1),\ (0,0,0,0,\varepsilon_z),\ S_2\Bigr), &&\varepsilon_z\in\mathbb{C}^*. \label{eq:famD2b}
\end{align}
Suppose $\varepsilon_y=-\frac{1}{2}$ and $\delta_y=\tfrac{1}{4\varepsilon_z}$, then we have the family
\begin{equation}
\text{(iii)}\quad\Bigl(\bigl(\tfrac12,0,0,0,0\bigr),\ \bigl(0,0,0,\tfrac{1}{4\varepsilon_z},-\tfrac12\bigr),\ \bigl(0,0,0,\tfrac12,\varepsilon_z\bigr),\ S_2\Bigr), \qquad \varepsilon_z\in\mathbb{C}^*. \label{eq:famD4}
\end{equation}

If $\varepsilon_z=0$, then $\varepsilon_y\in\{0,-1\}$ by Eq.\eqref{eq:S2b}, and Eq.\eqref{eq:S2a} gives $\delta_y=0$ or $\alpha_x=1+\varepsilon_y$, hence we have the two families
\begin{align}
\text{(iv)}&\quad\Bigl(\bigl(\alpha_x,0,0,0,0\bigr),\ (0,0,0,\delta_y,0),\ (0,0,0,1,0),\ S_2\Bigr), \qquad \delta_y(\alpha_x-1)=0, \label{eq:famD1}\\
\text{(v)}&\quad\Bigl(\bigl(\alpha_x,0,0,0,0\bigr),\ (0,0,0,\delta_y,-1),\ \mathbf{0},\ S_2\Bigr), \qquad \delta_y\alpha_x=0. \label{eq:famD1b}
\end{align}
Families \text{(i)--(v)} exhaust the solutions with central column $S_2$.

By Lemma~\ref{lemma of stabilizer}(iv) the stabilizer of the type is $\{\varphi_{0,0,0,d,e}:de=1\}\cup\{s\circ\varphi_{0,0,0,d,e}:de=-1\}$. For $\varphi=\varphi_{0,0,0,d,\tfrac1d}$ one obtains from Eq.\eqref{eq:conjugation}
\[
(T_\varphi\mathcal{L})_x=D(\alpha_x,0,0,0,0),\qquad (T_\varphi\mathcal{L})_y=D(0,0,0,\delta_y d^2,\varepsilon_y),\qquad (T_\varphi\mathcal{L})_z=D\Bigl(0,0,0,\delta_z,\frac{\varepsilon_z}{d^2}\Bigr):
\]
$\alpha_x$, $\varepsilon_y$ and $\delta_z$ are fixed, while $\delta_y$ and $\varepsilon_z$ are rescaled by $d^2$ and $d^{-2}$. For $\varphi=s\circ\varphi_{0,0,0,d,e}$ with $de=-1$, the involution $s$ interchanges the $y$- and $z$-columns with the sign pattern of \eqref{eq:sconj}, direct computations give
\begin{align*}
s\circ\varphi_{0,0,0,d,e}:\quad
&\text{(i)}\ \mapsto\ \text{(v) with }\alpha_x=0,\ \delta_y\neq0,\qquad &&\text{(ii)}\ \mapsto\ \text{(iv) with }\alpha_x=1,\ \delta_y\ne0, \\
&\text{(iii)}\ \mapsto\ \text{(iii) with }(\delta_y,\varepsilon_z)\text{ transposed},\qquad &&\text{(iv) with }\delta_y=0\ \mapsto\ \text{(v) with the same }\alpha_x.
\end{align*}

Therefore, each tuple of family \text{(iv)} with $\delta_y=0$ is fixed by the $G^+$-part and is mapped by the $s$-part to family \text{(v)} with $\delta_y=0$ and the same $\alpha_x$, hence these tuples form one orbit for each $\alpha_x\in\mathbb{C}$, represented by
\[
D_1=\bigl((\alpha_x,0,0,0,0),\ \mathbf{0},\ (0,0,0,1,0),\ (1,2,0,0,0)\bigr),\qquad \alpha_x\in\mathbb{C}.
\]
The family \text{(iv)} with $\alpha_x=1$ and $\delta_y\neq0$ is normalized by $d^2=1/\delta_y$ to $D_2$, and its orbit contains family \text{(ii)}. The family \text{(i)} (equivalently \text{(v)} with $\alpha_x=0$, $\delta_y\neq0$) is normalized by $d^2=\varepsilon_z$ to
\[
D_3=\bigl(\mathbf{0},\ \mathbf{0},\ (0,0,0,1,1),\ (1,2,0,0,0)\bigr),
\]
and in family \text{(iii)} the product $\delta_y\varepsilon_z=\frac{1}{4}$ is invariant under $G^+$ and $sG^+$, whose action on $(\delta_y,\varepsilon_z)$ is by $(d^2\delta_y,\,d^{-2}\varepsilon_z)$ and by $(\lambda\varepsilon_z,\,\lambda^{-1}\delta_y)$ respectively. Taking $d^2=2\varepsilon_z$ in the $G^+$-action makes both entries equal to $\frac12$, so that \text{(iii)} is a single orbit, met by the symmetric representative
\[
D_4=\Bigl(\bigl(\tfrac12,0,0,0,0\bigr),\ \bigl(0,0,0,\tfrac12,-\tfrac12\bigr),\ \bigl(0,0,0,\tfrac12,\tfrac12\bigr),\ (1,2,0,0,0)\Bigr)
\]

Every element of the stabilizer fixes $\alpha_x$. It also preserves the number of nonzero entries among $\delta_y,\varepsilon_z$, although its $sG^+$-part interchanges the two entries. The representative $D_1$ has no nonzero entry, $D_4$ has two, and $D_2,D_3$ have one. Finally, $D_2$ has $\alpha_x=1$ and $D_3$ has $\alpha_x=0$, so they are not isomorphic. Hence $D_1(\alpha_x)\cong D_1(\alpha_x')$ if and only if $\alpha_x=\alpha_x'$, and the four listed types are pairwise non-isomorphic. This proves (D).

\emph{Case 5: $p_t=Q$.}

Substituting $p_t=(0,0,0,1,0)$ into Eqs.\eqref{post-lie product x,y}--\eqref{post-lie product z,t}, the equations of the pairs $(x,t)$, $(y,t)$ and $(z,t)$ give $\alpha_z=\beta_z=\gamma_z=\varepsilon_z=0$, $\delta_z=\alpha_x-\beta_x$ and $\beta_y=1+\alpha_y$, thus we have
\begin{equation}\label{eq:Q-px-py-pz}
  p_x=(\alpha_x,\beta_x,\gamma_x,\delta_x,\varepsilon_x),\qquad p_y=(\alpha_y,1+\alpha_y,\gamma_y,\delta_y,\varepsilon_y), \qquad p_z=(0,0,0,\delta_z,0).
\end{equation}
The remaining pairs give
\begin{equation}\label{eq:E-cons}
\delta_z=1+\varepsilon_y,\qquad \varepsilon_x=\delta_z(1-\delta_z),\qquad (1+\alpha_y)\gamma_x=\beta_x\gamma_y,\qquad \gamma_y=(1+\alpha_y)\delta_x-\beta_x\delta_y,
\end{equation}
Conversely, every tuple of the form Eq.\eqref{eq:Q-px-py-pz} satisfying $\delta_z=\alpha_x-\beta_x$ and Eq.\eqref{eq:E-cons} solves Eqs.\eqref{post-lie product x,y}--\eqref{post-lie product z,t}. Hence the solutions whose central column is exactly $Q$ are precisely the tuples \eqref{eq:Q-px-py-pz} with $\delta_z=\alpha_x-\beta_x=1+\varepsilon_y$ and \eqref{eq:E-cons}.

By Lemma~\ref{lemma of stabilizer}(v) the stabilizer of the column $Q$ within $G^+$ is $\{\varphi_{a,b,c,1,e}:e\neq0\}$, moreover $T_sQ=D(0,0,0,0,1)$, and applying $\varphi_{a,b,c,d,e}\in G^+$ to $D(0,0,0,0,1)$ yields the central column $D(0,0,0,0,e)$, $e\neq0$. Hence no element of $sG^+$ sends a product with central column $Q$ to a product with
central column $Q$, and two products whose central column is exactly $Q$ are isomorphic if and only if they are related by some $\varphi=\varphi_{a,b,c,1,e}$ with $e\neq0$. A direct computation gives, with
\begin{equation}\label{eq:E-prime}
\alpha'_x=\alpha_x+a\,\alpha_y,\qquad \beta'_x=\beta_x+a\,(1+\alpha_y),\qquad \delta'_z=\delta_z-a,
\end{equation}
the columns
\begin{equation}\label{eq:E-action}
\begin{aligned}
(T_\varphi L)_x&=D\Big(\alpha'_x,\ \beta'_x,\ \frac{\gamma_x+a\gamma_y+\beta'_x(ab+c)}{e},\ \frac{\delta_x+a\delta_y+b(\delta_z-\alpha'_x)+c}{e},\ \delta'_z(1-\delta'_z)\Big),\\
(T_\varphi L)_y&=D\Big(\alpha_y,\ 1+\alpha_y,\ \frac{\gamma_y+(1+\alpha_y)(ab+c)}{e},\ \frac{\delta_y-(1+\alpha_y)b}{e},\ \delta'_z-1\Big),\\
(T_\varphi L)_z&=D(0,0,0,\delta'_z,0),\\
(T_\varphi L)_t&=Q.
\end{aligned}
\end{equation}
In particular $\alpha_y$ is invariant, and the relations \eqref{eq:E-cons} are preserved.

Taking $a=\delta_z-1$ in \eqref{eq:E-prime} brings $\delta'_z$ to $1$, hence every orbit meets the set of solutions with $\delta_z=1$, on which $\alpha_x=1+\beta_x$ and $\varepsilon_x=\varepsilon_y=0$. An element $\varphi_{a,b,c,1,e}$ preserves this set if and only if $a=0$, and for such an element one has
\begin{equation}\label{eq:E-slice}
\delta'_y=\frac{\delta_y-(1+\alpha_y)b}{e},\qquad \delta'_x=\frac{\delta_x-b\beta_x+c}{e},\qquad \gamma'_y=\frac{\gamma_y+(1+\alpha_y)c}{e},\qquad \gamma'_x=\frac{\gamma_x+\beta_xc}{e},
\end{equation}
while $(\alpha_x,\beta_x,\alpha_y)$ is fixed.

If $1+\alpha_y\neq0$, taking $b=\frac{\delta_y}{1+\alpha_y}$ and $c=b\beta_x-\delta_x$ in \eqref{eq:E-slice} gives $\delta'_y=\delta'_x=0$, and then \eqref{eq:E-cons} forces $\gamma'_y=\gamma'_x=0$. Hence the orbit meets
\[
E_1(\alpha_x,\alpha_y):\quad \bigl((\alpha_x,\alpha_x-1,0,0,0),\ (\alpha_y,\alpha_y+1,0,0,0),\ (0,0,0,1,0),\ Q \Bigr),
\]
at the point $(\alpha_x,\alpha_y)$, where $\alpha_y\neq-1$.

If $\alpha_y=-1$, then \eqref{eq:E-cons} gives $\gamma_y=-\beta_x\delta_y$ and $\beta_x\gamma_y=0$, thus we have $\gamma_y=0$ and $\beta_x\delta_y=0$. If $\beta_x\neq0$, then $\delta_y=0$, taking $c=-\frac{\gamma_x}{\beta_x}$ and $b=\frac{\beta_x\delta_x-\gamma_x}{\beta_x^2}$ in \eqref{eq:E-slice} gives $\delta'_y=\gamma'_y=\delta'_x=\gamma'_x=0$, and the orbit meets $E_1(\alpha_x,-1)$ with $\alpha_x=1+\beta_x\neq1$. If $\beta_x=0$, then $\alpha_x=1$, and taking $c=-\delta_x$ yields $\delta'_x=0$ together with
\[
(T_\varphi L)_x=D(1,0,\tfrac{\gamma_x}{e},0,0),\qquad (T_\varphi L)_y=D(-1,0,0,\tfrac{\delta_y}{e},0),
\]
while $b$ acts trivially.  Thus the stabilizer $\{\varphi_{a,b,c,1,e}\}$ acts on the parameter plane $(\gamma_x,\delta_y)$ by simultaneous scaling
\[
(\gamma_x,\delta_y)\ \longmapsto\ \bigl(\frac{\gamma_x}{e},\ \frac{\delta_y}{e}\bigr), \qquad e\in\mathbb{C}^{*}.
\]
This action has three orbit types: the fixed orbit $\{(\gamma_x,\delta_y)=(0,0)\}$; the punctured axis $\{\gamma_x=0,\ \delta_y\neq 0\}$, where the scaling is normalized by taking $e=\delta_y$; and its complement $\{\gamma_x\neq 0\}$, on which $\rho=\frac{\delta_y}{\gamma_x}$ is a complete invariant and every orbit meets the
slice $\gamma_x=1$ exactly once, the normalization being $e=\gamma_x$.  Hence each orbit meets exactly one of the tuples
\[
E_2(\gamma_x,\delta_y):\quad \bigl((1,0,\gamma_x,0,0),\ (-1,0,0,\delta_y,0),\ (0,0,0,1,0),\ Q \Bigr), \quad (\gamma_x,\delta_y)\in \mathcal{R}.
\]

The two cases exhaust all solutions with central column $Q$, therefore every product with central column $Q$ is isomorphic to some $E_1(\alpha_x,\alpha_y)$ with $(\alpha_x,\alpha_y)\neq(1,-1)$, or to some $E_2(\gamma_x,\delta_y)$ from the above list. It remains to show that the representatives are pairwise non-isomorphic. If $\mathcal{L}$ and $\mathcal{L}'$ are two products with $\delta_z=1$ and $T_\varphi \mathcal{L}=\mathcal{L}'$ for some $\varphi_{a,b,c,1,e}$, then $\delta'_z=\delta_z-a=1$ forces $a=0$, hence every isomorphism between products with $\delta_z=1$ fixes $(\alpha_x,\beta_x,\alpha_y)$. Now $E_1(\alpha_x,\alpha_y)$ has $(\alpha_y,\beta_x)=(\alpha_y,\alpha_x-1)$, whereas $E_2(\gamma_x,\delta_y)$ has $(\alpha_y,\beta_x)=(-1,0)$. It follows that $E_1(\alpha_x,\alpha_y)\cong E_1(\alpha_x',\alpha_y')$ if and only if $\alpha_x=\alpha_x'$ and $\alpha_y=\alpha_y'$. $E_1(\alpha_x,-1)$ with $\alpha_x\neq1$ is separated from every $E_2$ by $\beta_x=\alpha_x-1\neq0$, and $E_1(1,\alpha_y)$ with $\alpha_y\neq-1$ by $\alpha_y\neq-1$, and that $E_2(\gamma_x,\delta_y)\cong E_2(\gamma_x',\delta_y')$ if and only if $(\gamma_x',\delta_y')=(\frac{\gamma_x}{e},\frac{\delta_y}{e})$ for some $e\in\mathbb C^*$, i.e., if and only if $(\gamma_x,\delta_y)=(\gamma_x',\delta_y')=(0,0)$, or $\gamma_x\gamma_x'\neq0$ and $\frac{\delta_y}{\gamma_x}=\frac{\delta_y'}{\gamma_x'}$, or $\gamma_x=\gamma_x'=0$ with $\delta_y,\delta_y'\neq0$. In particular the listed representatives are pairwise non-isomorphic, and each orbit meets exactly one of them. This proves (E).
\end{proof}

\subsection{Classification when the central left multiplication is zero}\label{sec:zero}
Throughout this subsection, $p_t=\mathbf{0}$, and a product is written as the triple $(p_x,p_y,p_z)$. By Lemma~\ref{lem:diagonal}, the number of nonzero columns among $p_y^{\mathrm d}$ and $p_z^{\mathrm d}$ is an isomorphism invariant. We consider the three possible values separately.

\subsubsection{Two nonzero diagonal columns}
\begin{theorem}\label{thm:zero-two}
Every post-Lie product with $p_t=\mathbf{0}$ and $p_y^{\mathrm d},p_z^{\mathrm d}\ne0$ is isomorphic to exactly one of the following four products:
\begin{align}
\mathrm F_{\eta,\tau}:\quad &\bigl((1-\tau,-\eta-\tau,0,0,0),\ (1,2,0,0,\eta),\ (1,2,0,\tau,0)\bigr), \qquad (\eta,\tau)\in\{(0,0),(0,1),(-1,1)\},\label{eq:Ffamily}\\
\mathrm F_*:\quad &\bigl((1,0,0,0,0),\ (0,1,0,0,0),\ (1,1,0,0,0)\bigr).
\label{eq:Fstar}
\end{align}
\end{theorem}

\begin{proof}
The first two equations in Eq.\eqref{post-lie product y,z}, with $p_t=\mathbf{0}$, are
\begin{equation}\label{eq:two-diagonal}
\alpha_y(\beta_z-2\alpha_z)=0,\qquad \beta_y\beta_z-\alpha_y\beta_z-\alpha_z\beta_y=0.
\end{equation}
If $\alpha_y\ne0$, then $\beta_z=2\alpha_z$. Since $p_z^{\mathrm d}\ne0$, we have $\alpha_z\ne0$, and consequently $\beta_y=2\alpha_y$. If $\alpha_y=0$, then $\beta_y\ne0$, so $\beta_z=\alpha_z\ne0$. These give two cases.

Suppose first that $\beta_y=2\alpha_y$ and $\beta_z=2\alpha_z$, with $\alpha_y\alpha_z\ne0$. In Eq.\eqref{eq:conjugation}, take
\[
b=\frac{\delta_y}{\alpha_y},\qquad a=\frac{\varepsilon_z}{\alpha_z},\qquad d=\frac1{\alpha_y},\qquad e=\frac1{\alpha_z}.
\]
The transformed columns satisfy
\[
p_y=(1,2,\gamma_y,0,\eta),\qquad p_z=(1,2,\gamma_z,\tau,0),
\]
where $\eta:=\varepsilon_y-\frac{\alpha_y}{\alpha_z}\varepsilon_z,\tau:=\delta_z-\frac{\alpha_z}{\alpha_y}\delta_y$.

The remaining equations give
\[
\alpha_x=1-\tau,\quad \beta_x=-\eta-\tau,\quad \delta_x=\varepsilon_x=0,\quad \eta\in\{0,-1\},\quad \tau\in\{0,1\},\quad \gamma_y=\gamma_z.
\]
An additional central translation $\varphi_{0,0,c,1,1}$ makes $\gamma_y=\gamma_z=0$, because both coefficients change by $2c$. The third equation in Eq.\eqref{post-lie product x,y} then gives $\gamma_x=0$. Thus we obtain Eq.\eqref{eq:Ffamily}, initially with all four pairs $(\eta,\tau)\in\{0,-1\}\times\{0,1\}$.

By the diagonal columns, any element of $G^+$ carrying one of these normalized products to another must have $d=e=1$. Moreover, by $\delta_y=\gamma_y=\varepsilon_z=0$ we have $a=b=c=0$. It therefore fixes the product. Equation~\eqref{eq:swapfull} sends $(\eta,\tau)$ to $(-\tau,-\eta)$. This fixes $(0,0)$ and $(-1,1)$ and interchanges $(0,1)$ and $(-1,0)$. Hence exactly three orbits occur.

Suppose next that $\alpha_y=0$, $\beta_y\ne0$ and $\beta_z=\alpha_z\ne0$. The last two equations in Eq.\eqref{post-lie product y,z} give $\delta_y=\varepsilon_z=0$. Taking
\[
a=\frac{\varepsilon_y}{\beta_y},\qquad b=\frac{\delta_z}{\alpha_z},\qquad d=\frac1{\beta_y},\qquad e=\frac1{\alpha_z}
\]
makes $\varepsilon_y=\delta_z=0$ and normalizes the two diagonal columns to $(0,1)^{\mathsf T}$ and $(1,1)^{\mathsf T}$. Substitution in the equations gives
\[
\alpha_x=1,\quad\beta_x=\delta_x=\gamma_x=\varepsilon_x=0, \qquad \gamma_y=\gamma_z.
\]
An additional central translation $\varphi_{0,0,-\gamma_{y},1,1}$ makes the last two coefficients zero, since each changes by $c$. Its effect on $\gamma_x$ is zero, since $\beta_x=0$. Hence, we obtain $\mathrm F_*$. The two diagonal configurations are inequivalent under both $G^+$ and $sG^+$, therefore $\mathrm F_*$ is not isomorphic to any $\mathrm F_{\eta,\tau}$.
\end{proof}

\subsubsection{One nonzero diagonal column}
By the preceding case analysis, exactly one of the diagonal columns $p_y^{\mathrm d}$ and $p_z^{\mathrm d}$ vanishes, so we are left with two
cases:
\[
\text{(i)}\quad p_y^{\mathrm d}\neq 0,\ p_z^{\mathrm d}=0; \qquad\qquad \text{(ii)}\quad p_y^{\mathrm d}= 0,\ p_z^{\mathrm d}\neq0 .
\]
We claim that the two cases are isomorphic. Indeed, let $\mathcal{P}$ be a product in case (ii), then by Lemma \ref{lem:diagonal}, $s\cdot \mathcal{P}$ lies in case (i). Hence both cases are therefore isomorphic, and by (i)--(ii) one of them always occurs, we may thus assume that $p_y^{\mathrm d}\neq 0$ and $p_z^{\mathrm d}= 0$. An isomorphism between two products satisfying these conditions belongs to $G^+$, since every element of $sG^+$ interchanges the zero and nonzero diagonal columns.

\begin{theorem}\label{thm:zero-one}
Every post-Lie product with $p_t=\mathbf{0}$ and exactly one nonzero column among $p_y^{\mathrm d},p_z^{\mathrm d}$ is isomorphic to exactly one member of the following families. In each family $\tau\in\{0,1\}$.
\begin{enumerate}
\item[\rm(G1)] \quad $\bigl((\beta_x+1,\beta_x,0,0,0),\ (1,\rho,0,0,0),\ (0,0,0,\tau,0)\bigr)$, where $\rho\ne1$ and $(\rho,\beta_x)\ne(0,0)$.
\item[\rm(G2)] \quad $\bigl((1,0,\gamma_x,0,0),\ (1,0,\gamma_y,0,0),\ (0,0,0,\tau,0)\bigr)$, where $(\gamma_x,\gamma_y)\in\mathcal R$.
\item[\rm(G3)] \quad $\bigl((\xi+1,0,0,0,\varepsilon_x),\ (1,1,0,0,\xi),\ (0,0,\gamma_z,\tau,0)\bigr)$, where $\xi\in\{0,-1\}$ and $(\xi+\tau)\gamma_z=0$. 
\item[\rm(G4)] \quad $\bigl((\alpha_x,\alpha_x-1,0,0,0),\ (0,1,0,0,0),\ (0,0,0,\tau,0)\bigr)$, where $\alpha_x\ne \tau$.
\item[\rm(G5)] \quad $\bigl((\tau,\tau-1,0,\delta_x,0),\ (0,1,0,\delta_y,0),\ (0,0,0,\tau,0)\bigr)$, where $(\delta_x,\delta_y)\in\mathcal R$.
\end{enumerate}
There are no identifications between distinct listed parameters or between different families.
\end{theorem}

\begin{proof}
Since $p_y^{\mathrm d}=(\alpha_y,\beta_y)^{\mathsf{T}}\neq 0$ and $\alpha_z=\beta_z=0$, the first two equations in Eq.\eqref{post-lie product x,z} imply $\varepsilon_z=0$. The remaining equations are equivalent to
\begin{equation}\label{eq:one-reduction}
\left\{
\begin{aligned}
&\alpha_x=\beta_x+\varepsilon_y+1,\\
&\delta_z-\delta_{z}^{2}=0,\\
&(\beta_y-\alpha_y)\varepsilon_x+\varepsilon_y(\varepsilon_y+1)=0,\\
&\alpha_y\delta_x+(\delta_z-\alpha_x)\delta_y=0,\\
&\beta_y\gamma_x-\beta_x\gamma_y+\delta_y\gamma_z=0,\\
&(\beta_y-\alpha_y)\gamma_z=0,\\
&(\varepsilon_y+\delta_z)\gamma_z=0.
\end{aligned}
\right.
\end{equation}
Conversely, these relations, together with $\alpha_z=\beta_z=\varepsilon_z=0$, imply all thirty equations. We solve Eq.\eqref{eq:one-reduction} according to the diagonal column $(\alpha_y,\beta_y)^{\mathsf T}$. Write $\tau:=\delta_z$, then $\tau\in \{0,1\}$.

\emph{Case 1: $\alpha_y\ne0$ and $\beta_y\ne \alpha_y$.}

Take $a=-\frac{\varepsilon_y}{\alpha_y-\beta_y}$, $b=\frac{\delta_y}{\alpha_y}$, $c=0$, and $d=\frac{1}{\alpha_y}$. The transformed product has $\alpha_y'=1$, $\beta_y'=\frac{\beta_y}{\alpha_y}$, $\varepsilon_y'=\delta_y'=\gamma_z'=0$ and $\alpha_x'=\beta_x'+1$, where $\beta_x'=\beta_x-\frac{\varepsilon_y\beta_y}{\alpha_y-\beta_y}$. The third and fourth equations in Eq.~\eqref{eq:one-reduction} give $\varepsilon_x'=\delta_x'=0$. Write $\rho:=\beta_y'$, then we have $\rho\neq1$. Substituting these values into Eq.~\eqref{eq:one-reduction}, then we obtain
\begin{equation}\label{eq:G12-constraint}
\rho\gamma_x'=\beta_x'\gamma_y'.
\end{equation}
Moreover, $\varphi_{0,0,c,1,e}\in G^+$ preserves the normal form, and on the remaining coefficients it acts by
\begin{equation}\label{eq:G12-action}
\gamma_x''=\frac{\gamma_x'+\beta_x'c}{e},\qquad \gamma_y''=\frac{\gamma_y'+\rho c}{e}, \qquad c\in \mathbb{C},\quad e\in \mathbb{C}^{*}.
\end{equation}

If $\rho \ne0$, choose $c=-\frac{\gamma_y'}{\beta_y'}$, then $\gamma_y''=0$ and Eq.~\eqref{eq:G12-constraint} forces $\gamma_x''=0$. If $\rho=0$ and $\beta_x'\ne0$, Eq.~\eqref{eq:G12-constraint} gives $\gamma_y'=0$, and the choice $c=-\frac{\gamma_x'}{\beta_x'}$ makes $\gamma_x''=\gamma_y''=0$. These two branches give (G1). The restrictions $\rho\ne1$ and $(\rho,\beta_x')\ne(0,0)$ in (G1) encode precisely $\rho\ne\alpha_y'$ and the exclusion of the remaining branch. If $\rho=\beta_x'=0$, Eq.~\eqref{eq:G12-constraint} is vacuous and Eq.~\eqref{eq:G12-action} is the simultaneous scaling, thus Eq.~\eqref{eq:projective-pairs} selects a unique representative, giving (G2).

Finally, any isomorphism between two normalized representatives lies in $\{\varphi_{0,0,c,1,e}\}$ and fixes $\rho$, $\beta_x'$, $\tau$. On (G1)-representatives it satisfies $c=0$ and acts trivially and on (G2)-representatives it preserves the $\mathcal R$-class of $(\gamma_x',\gamma_y')$. Hence the displayed parameters are complete invariants, and (G1) is separated from (G2) by the invariant $(\rho,\beta_x')\ne(0,0)$.

\emph{Case 2: $\alpha_y=\beta_y\ne0$.}

The third equation in Eq.~\eqref{eq:one-reduction} gives $\varepsilon_y(\varepsilon_y+1)=0$. Write $\xi:=\varepsilon_y\in\{0,-1\}$. Since $\alpha_y=\beta_y$, we have $\varepsilon_y'=\varepsilon_y+a(\alpha_y-\beta_y)=\varepsilon_y$ for every $\varphi_{a,b,c,d,e}\in G^{+}$, thus $\xi$ is invariant. Take
$a=0, b=\frac{\delta_y}{\alpha_y}, c=-\frac{\gamma_y}{\alpha_y}, d=\frac{1}{\alpha_y}, e=1$, then the transformed product has $\alpha_y'=\beta_y'=1$, $\varepsilon_y'=\xi$, $\delta_y'=\gamma_y'=0$, $\delta_z'=\tau$, and $\gamma_z'=\alpha_y\gamma_z$. The fourth and fifth equations in Eq.~\eqref{eq:one-reduction} give $\delta_x'=\gamma_x'=0$, and the first one gives $\alpha_x'=\beta_x'+\xi+1$. The third equation is now automatic and leaves $\varepsilon_x'=\alpha_y\varepsilon_x$ unrestricted. Thus every product in this case is isomorphic to one of the form
\[
\bigl((\beta_x+\xi+1,\ \beta_x,\ 0,\ 0,\ \varepsilon_x),\ (1,1,0,0,\xi),\ (0,0,\gamma_z,\tau,0)\bigr), \qquad (\xi+\tau)\gamma_z=0,
\]
the last relation being the seventh equation in Eq.~\eqref{eq:one-reduction}.

Moreover, the elements of $G^{+}$ preserving this normal form are exactly $\varphi_{a,0,0,1,e}$. Conversely, $\varphi_{a,0,0,1,e}$ preserves every displayed condition. On the remaining coefficients it acts by
\begin{equation}\label{eq:G3-action}
\beta_x''=\beta_x+a,\qquad \varepsilon_x''=\varepsilon_x+(2\xi+1)a,\qquad \gamma_z''=\gamma_z, \qquad a\in\mathbb{C},\quad e\in\mathbb{C}^{*}.
\end{equation}
where the second formula combines $\varepsilon_x+a(\alpha_x-\beta_x)$ with the contribution $a\,\varepsilon_y=a\xi$ of the $y$-column to the $x$-column, and $e$ acts trivially on all displayed coefficients. Taking $a=-\beta_x$ makes $\beta_x=0$ and replaces $\varepsilon_x$ by the unrestricted value $\varepsilon_x-(2\xi+1)\beta_x$, giving (G3).

Finally, any isomorphism between two normalized representatives lies in $\{\varphi_{a,0,0,1,e}\}$ and fixes $\xi$, $\tau$, $\gamma_z$. On (G3)-representatives it satisfies $a=0$ and acts trivially, since $e$ acts trivially. Hence the displayed parameters are complete invariants, and (G3) is
separated from (G1), (G2) by the invariant $\rho=1$, and from (G4), (G5) by the diagonal column $p_y^{\mathrm d}=(1,1)^{\mathsf{T}}$.

\emph{Case 3: $\alpha_y=0$ and $\beta_y\ne0$.}

Take $a=\frac{\varepsilon_y}{\beta_y}$, $b=0$, $c=-\frac{\gamma_y}{\beta_y}$, $d=\frac{1}{\beta_y}$, and $e=1$. The transformed product has $\alpha_y'=0$, $\beta_y'=1$, $\varepsilon_y'=\gamma_y'=0$, $\delta_z'=\tau$, and $\gamma_z'=\beta_y\gamma_z$. The remaining coefficients of the first two columns are $\delta_y'=\frac{\delta_y}{\beta_y}$ and $\delta_x'=\delta_x+\frac{\varepsilon_y}{\beta_y}\,\delta_y$. The first equation in Eq.~\eqref{eq:one-reduction} gives $\beta_x'=\alpha_x'-1$, the third gives $\varepsilon_x'=0$, the fifth gives $\gamma_x'=0$, and the sixth gives $\gamma_z'=0$. The fourth equation reduces to
\begin{equation}\label{eq:G45-constraint}
(\tau-\alpha_x')\,\delta_y'=0 .
\end{equation}
Thus every product in this case is isomorphic to one of the form
\[
\bigl((\alpha_x,\ \alpha_x-1,\ 0,\ \delta_x,\ 0),\ (0,1,0,\delta_y,0),\ (0,0,0,\tau,0)\bigr). \qquad (\tau-\alpha_x)\,\delta_y=0,
\]

Moreover, the elements of $G^{+}$ preserving this normal form are exactly $\varphi_{0,b,0,1,e}$. Conversely, $\varphi_{0,b,0,1,e}$ preserves every displayed condition. On the remaining coefficients it acts by
\begin{equation}\label{eq:G45-action}
\delta_x''=\frac{\delta_x+(\tau-\alpha_x)\,b}{e},\qquad \delta_y''=\frac{\delta_y}{e},\qquad b\in\mathbb{C},\quad e\in\mathbb{C}^{*}.
\end{equation}
All other displayed coefficients are fixed, and $e$ acts trivially on them.

If $\alpha_x\ne\tau$, Eq.~\eqref{eq:G45-constraint} gives $\delta_y=0$, and the choice $b=-\frac{\delta_x}{\tau-\alpha_x}$ with $e=1$ makes $\delta_x=0$, giving (G4). If $\alpha_x=\tau$, Eq.~\eqref{eq:G45-constraint} is vacuous and Eq.~\eqref{eq:G45-action} is the simultaneous scaling $(\delta_x,\delta_y)\mapsto\frac{1}{e}(\delta_x,\delta_y)$, thus Eq.~\eqref{eq:projective-pairs} selects a unique representative $(\delta_x,\delta_y)\in\mathcal R$, giving (G5).

Finally, any isomorphism between two normalized representatives lies in $\{\varphi_{0,b,0,1,e}\}$ and fixes $\alpha_x$, $\beta_x$, $\tau$. On (G4)-representatives it satisfies $b=0$, since $\delta_x=\delta_y=0$ at both ends forces $(\tau-\alpha_x)b=0$, and acts trivially, since $e$ acts trivially. On (G5)-representatives it preserves the $\mathcal R$-class of $(\delta_x,\delta_y)$. Hence the displayed parameters are complete invariants, and (G4) is separated from (G5) by the invariant $\alpha_x\ne\tau$ versus $\alpha_x=\tau$, and both are separated from (G1)--(G3) by the diagonal column $p_y^{\mathrm d}=(0,1)^{\mathsf{T}}$.
\end{proof}

\subsubsection{Two zero diagonal columns}
By the preceding two subsubsections, it remains to consider the products with $p_t=\mathbf0$ and $p_y^{\mathrm d}=p_z^{\mathrm d}=0$. They are precisely the triples
\begin{equation}\label{eq:zero-abbreviations}
p_x=(\alpha_x,\beta_x,\gamma_x,\delta_x,\varepsilon_x),\qquad p_y=(0,0,\gamma_y,\delta_y,\varepsilon_y), \qquad p_z=(0,0,\gamma_z,\delta_z,\varepsilon_z).
\end{equation}
For this subsubsection only, use the abbreviations
\begin{equation*}
\theta=(\alpha_x,\beta_x,\gamma_y,\delta_y,\varepsilon_y,\gamma_z,\delta_z,\varepsilon_z), \qquad  w=(\gamma_x,\delta_x,\varepsilon_x)^{\mathsf T}.
\end{equation*}

In the two preceding subsubsections every product was carried to a unique normal form. In this case the residual parameters need not have a unique representative before the translation action is removed. The coordinates collected in $w$ are still moved by the unipotent automorphisms $\varphi_{a,b,c,1,1}$, and once the essential parameters collected in $\theta$ are normalized, a residual group of scalings acts on the coset of $w$.

\begin{lemma}\label{lem:zero-equations}
The triples in Eq.\eqref{eq:zero-abbreviations} is a post-Lie product if and only if 
\begin{equation}\label{eq:zero-core-equations}
\begin{aligned}
\delta_y\varepsilon_z+\varepsilon_y(\varepsilon_y+1)&=0,& \delta_y\varepsilon_z+\delta_z(\delta_z-1)&=0,\\
\delta_y(\beta_x-2\alpha_x+\varepsilon_y+\delta_z+1)&=0,& \varepsilon_z(\beta_x-2\alpha_x-\varepsilon_y-\delta_z+1)&=0,\\
(\varepsilon_y+1-\alpha_x)\gamma_y+\delta_y\gamma_z&=0,& \varepsilon_z\gamma_y+(\alpha_x+\delta_z-1-\beta_x)\gamma_z&=0.
\end{aligned}
\end{equation}
For every such $\theta$, put
\begin{equation}\label{eq:translation-space}
\begin{aligned}
N_\theta&=\Span\left\{
\begin{pmatrix}\gamma_y\\ \delta_y\\ \alpha_x-\beta_x+\varepsilon_y\end{pmatrix},
\begin{pmatrix}\gamma_z\\ \delta_z-\alpha_x\\ \varepsilon_z\end{pmatrix},
\begin{pmatrix}\beta_x\\0\\0\end{pmatrix}\right\},
& W_\theta&=\mathbb C^3/N_\theta.
\end{aligned}
\end{equation}
The translations $\varphi_{a,b,c,1,1}$ fix $\theta$ and have exactly the cosets $w+N_\theta$ as their orbits on $w$.
\end{lemma}

\begin{proof}
Substituting $\alpha_y=\beta_y=\alpha_z=\beta_z=0$ and $p_t=\mathbf0$ into Eqs.\eqref{post-lie product x,y}--\eqref{post-lie product z,t} gives Eq.\eqref{eq:zero-core-equations}. For $\varphi=\varphi_{a,b,c,d,e}$, Eqs.\eqref{eq:transport} and \eqref{eq:conjugation} give
\begin{equation}\label{eq:zero-action}
\theta'=\bigl(\alpha_x,\ \beta_x,\ \frac{\gamma_y}{e},\ \frac{d\delta_y}{e},\ \varepsilon_y,\ \frac{\gamma_z}{d},\ \delta_z,\ \frac{e\varepsilon_z}{d}\bigr),\quad w'=\operatorname{diag}\bigl((de)^{-1},\,e^{-1},\,d^{-1}\bigr)\bigl(w+a\,u_1+b\,u_2+(ab+c)\,u_3\bigr),
\end{equation}
where $u_1,u_2,u_3$ are the three generators of $N_\theta$ in Eq.\eqref{eq:translation-space}, in order. For $d=e=1$ this fixes $\theta$ and moves $w$ by $a\,u_1+b\,u_2+(ab+c)\,u_3$. The three coefficients $a,b,ab+c$ can be chosen independently, since $c$ is arbitrary. Hence the orbit is exactly $w+N_\theta$.
\end{proof}

\begin{proposition}\label{prop:zero-zero-normal-forms}
Every post-Lie product satisfying \eqref{eq:zero-core-equations} is isomorphic to a product whose essential parameter $\theta$ belongs to one of the following three disjoint families. In each family $\gamma_y\in\{0,1\}$ and $w\in\mathbb C^3$ is arbitrary. 
\begin{enumerate}
\item[\rm(H0)]
\[
\theta=(\alpha_x,\beta_x,\gamma_y,0,\varepsilon_y,\gamma_z,\delta_z,0),
\]
where $\varepsilon_y\in\{0,-1\}$, $\delta_z\in\{0,1\}$, $\gamma_z\in\{0,1\}$, and $(\varepsilon_y+1-\alpha_x)\gamma_y=0, (\alpha_x+\delta_z-1-\beta_x)\gamma_z=0$.
\item[\rm(H1)]
\[
\theta=(\alpha_x,\,2\alpha_x-\varepsilon_y-\delta_z-1,\,\gamma_y,\,1,\,\varepsilon_y,\,(\alpha_x-\varepsilon_y-1)\gamma_y,\,\delta_z,\,0),
\]
where $\varepsilon_y\in\{0,-1\}$, $\delta_z\in\{0,1\}$, and $\gamma_z(\alpha_x-\varepsilon_y-2\delta_z)=0$.
\item[\rm(H2)]
\[
\theta=(\alpha_x,\,2\alpha_x-1,\,\gamma_y,\,1,\,\varepsilon_y,\,(\alpha_x-\varepsilon_y-1)\gamma_y,\,-\varepsilon_y,\,-\varepsilon_y(\varepsilon_y+1)),
\]
where $\varepsilon_y\notin\{0,-1\}$ and $\alpha_x(\alpha_x-1)\gamma_y=0$.
\end{enumerate}
\end{proposition}

\begin{proof}
The zero or nonzero status of $\delta_y,\varepsilon_z$ is preserved by $G^+$ and interchanged by $s$. We first normalize $\theta$ using \eqref{eq:zero-action}.

If $\delta_y=\varepsilon_z=0$, the first two equations in \eqref{eq:zero-core-equations} give $\varepsilon_y\in\{0,-1\}$ and $\delta_z\in\{0,1\}$. The last two equations give exactly the restrictions in \rm(H0). Independent choices of $e$ and $d$ make each nonzero coefficient $\gamma_y$ and $\gamma_z$ equal to $1$. This gives \rm(H0).

If exactly one of $\delta_y,\varepsilon_z$ is nonzero, apply $s$ if necessary to arrange $\delta_y\ne0$ and $\varepsilon_z=0$. Choose $\frac{d}{e}=\frac{1}{\delta_y}$, so that $\delta_y=1$. Then
\[
\varepsilon_y\in\{0,-1\},\quad \delta_z\in\{0,1\},\quad
\beta_x=2\alpha_x-\varepsilon_y-\delta_z-1,\quad
\gamma_z=(\alpha_x-\varepsilon_y-1)\gamma_y.
\]
The last equation in \eqref{eq:zero-core-equations} becomes
$\gamma_z(\alpha_x-\varepsilon_y-2\delta_z)=0$.
The remaining common scaling $d=e$ makes $\gamma_y=1$ if $\gamma_y\ne0$; if $\gamma_y=0$, then $\gamma_z=0$. This gives \rm(H1).

If $\delta_y\varepsilon_z\ne0$, the third and fourth equations in \eqref{eq:zero-core-equations} yield $\beta_x=2\alpha_x-1$ and $\varepsilon_y+\delta_z=0$. The first equation gives $\delta_y\varepsilon_z=-\varepsilon_y(\varepsilon_y+1)\ne0$. Normalize $\delta_y=1$ as above, obtaining $\varepsilon_z=-\varepsilon_y(\varepsilon_y+1), \gamma_z=(\alpha_x-\varepsilon_y-1)\gamma_y$.  The remaining equation reduces to $\alpha_x(\alpha_x-1)\gamma_y=0$. A common scaling makes $\gamma_y\in\{0,1\}$, giving \rm(H2).

Conversely, direct substitution verifies that every tuple in \rm(H0)--\rm(H2) satisfies \eqref{eq:zero-core-equations}. This proves the proposition.
\end{proof}

\begin{proposition}\label{prop:zero-zero-residual-orbits}
Fix a normalized parameter $\theta$ from \rm(H0)--\rm(H2), and let $N_\theta$ and $W_\theta=\mathbb C^3/N_\theta$ be as in \eqref{eq:translation-space}. Define
\begin{equation}\label{eq:residual-torus}
T_\theta=
\begin{cases}
\{(d,e)\in(\mathbb C^*)^2:\gamma_y(e-1)=\gamma_z(d-1)=0\}, & \text{\rm(H0)},\\[2pt]
\{(t,t):t\in\mathbb C^*\}, & \text{\rm(H1)},\text{\rm(H2)},\ \gamma_y=0,\\[2pt]
\{(1,1)\}, & \text{\rm(H1)},\text{\rm(H2)},\ \gamma_y=1.
\end{cases}
\end{equation}
The group $T_\theta$ acts on $W_\theta$ by
\begin{equation}\label{eq:quotient-scaling}
(d,e):\quad [w]\longmapsto
\left[\operatorname{diag}\bigl((de)^{-1},e^{-1},d^{-1}\bigr)w\right].
\end{equation}
This action is well defined. Writing $\Sigma_\theta=\{\theta\}\times\mathbb C^3$, the intersection of the $G^+$-orbit of $(\theta,w)$ with this fixed-parameter slice is
\[
\bigl(G^+\cdot(\theta,w)\bigr)\cap\Sigma_\theta
=\bigl\{(\theta,w'):[w']\in T_\theta\cdot[w]\bigr\}.
\]
In particular, for fixed $\theta$, the $G^+$-orbits are exactly the $T_\theta$-orbits on $W_\theta$. Moreover, no two distinct normalized parameters $\theta$ and $\theta'$ are $G^+$-equivalent.
\end{proposition}

\begin{proof}
By Lemma~\ref{lem:zero-equations}, the translations $\varphi_{a,b,c,1,1}$ have already been removed in $W_\theta$, and they fix $\theta$. Modulo this translation subgroup, an element of $G^+$ fixes a normalized $\theta$ precisely when its scalars $(d,e)$ satisfy the conditions in \eqref{eq:residual-torus}, this is immediate from \eqref{eq:zero-action}. Hence the residual stabilizer is $T_\theta$, and its action on $w$ is \eqref{eq:quotient-scaling}. Since $T_\theta$ preserves $N_\theta$, this action descends to $W_\theta$, and the displayed description of its intersection with $\Sigma_\theta$ follows.

It remains to check that no $G^+$-element identifies two distinct normalized parameters. The coordinates $\alpha_x,\beta_x,\varepsilon_y,\delta_z$ are invariant under \eqref{eq:zero-action}. In \rm(H0), the conditions $\delta_y=\varepsilon_z=0$ and the normalization of $\gamma_y,\gamma_z$ to $0$ or $1$ force $e=1$ when $\gamma_y=1$ and $d=1$ when $\gamma_z=1$, otherwise the corresponding coefficient is zero. Thus every entry of $\theta$ is fixed. In \rm(H1) and \rm(H2), $\delta_y=1$ forces $d=e$, and $\gamma_y\in\{0,1\}$ forces $e=1$ when $\gamma_y=1$, all remaining entries are then determined. Hence distinct normalized parameters are not $G^+$-equivalent.
\end{proof}

\begin{theorem}\label{thm:zero-zero}
Every isomorphism class of products satisfying Eq.\eqref{eq:zero-core-equations} has a representative in the list \rm(H0)--\rm(H2) of Proposition~\ref{prop:zero-zero-normal-forms}. Among these representatives, the only identifications in addition to the $G^+$-equivalences described in Proposition~\ref{prop:zero-zero-residual-orbits} are the following.
\begin{enumerate}
\item[(i)] In \rm(H0), identify
\begin{equation}\label{eq:H0-involution}
\begin{aligned}
(\alpha_x,\beta_x,\gamma_y,0,\varepsilon_y,\gamma_z,\delta_z,0) &\longleftrightarrow (\alpha_x-\beta_x,-\beta_x,\gamma_z,0,-\delta_z,\gamma_y,-\varepsilon_y,0),\\ 
[(\gamma_x,\delta_x,\varepsilon_x)] &\longleftrightarrow [(-\gamma_x,\varepsilon_x,\delta_x)].
\end{aligned}
\end{equation}
\item[(ii)] In \rm(H1), there is no additional identification.
\item[(iii)] In \rm(H2), put
\[
q=\varepsilon_y(\varepsilon_y+1),\qquad
\lambda=
\begin{cases}
1,&\gamma_y=0,\\
\alpha_x-\varepsilon_y-1,&\gamma_y=1.
\end{cases}
\]
Then $q\lambda\ne0$. Identify the parameters
\((\alpha_x,\varepsilon_y,\gamma_y)\) and
\((1-\alpha_x,\varepsilon_y,\gamma_y)\), and simultaneously
\begin{equation}\label{eq:H2-involution}
[(\gamma_x,\delta_x,\varepsilon_x)]
\longleftrightarrow
\left[\left(-\frac{q}{\lambda^2}\gamma_x,\frac{\varepsilon_x}{\lambda},\frac{q}{\lambda}\delta_x\right)\right],
\end{equation}
where $q$ and $\lambda$ are evaluated at the source parameter
\((\alpha_x,\varepsilon_y,\gamma_y)\).
\end{enumerate}
\end{theorem}

\begin{proof}
By Proposition~\ref{prop:automorphisms}, $\Aut(\g)=G^+\cup sG^+$. Hence it suffices to determine when $sG^+$ identifies two representatives. Equation~\eqref{eq:swapfull} gives
\begin{equation}\label{eq:zero-swap}
\begin{aligned}
\theta\longmapsto(\alpha_x-\beta_x,\,-\beta_x,\,\gamma_z,\,-\varepsilon_z,\,-\delta_z,\,\gamma_y,\,-\varepsilon_y,\,-\delta_y),\qquad w\longmapsto(-\gamma_x,\,\varepsilon_x,\,\delta_x)^{\mathsf T}.
\end{aligned}
\end{equation}

In \rm(H0), the image is again in \rm(H0), and the formulas are exactly \eqref{eq:H0-involution}. Thus $s$ gives the stated involution.

In \rm(H1), the image has $\delta_y=0$ and $\varepsilon_z\ne0$. Suppose that $h=s\varphi$, with $\varphi\in G^+$, carries one \rm(H1) representative to another. Then $\varphi$ carries the first representative to $s$ of the second, which has $\delta_y=0$ and $\varepsilon_z\ne0$. This is impossible because $G^+$ preserves the zero or nonzero status of both $\delta_y$ and $\varepsilon_z$, while the first representative has $\delta_y=1$ and $\varepsilon_z=0$. Hence there is no additional identification in \rm(H1).

In \rm(H2), after applying $s$, the new $\delta_y$ equals $q$ and the new $\gamma_y$ equals $(\alpha_x-\varepsilon_y-1)\gamma_y$. If $\gamma_y=1$, the condition $\alpha_x(\alpha_x-1)=0$ and $\varepsilon_y\notin\{0,-1\}$ imply $\alpha_x-\varepsilon_y-1\ne0$. Apply the scaling with $d=\frac{\lambda}{q}$ and $e=\lambda$. It restores $\delta_y=1$ and $\gamma_y\in\{0,1\}$, replaces $\alpha_x$ by $1-\alpha_x$, and gives \eqref{eq:H2-involution}. The construction is involutive modulo the residual scaling group $T_\theta$, thus it defines an involution on the set of $T_\theta$-orbits.

Since every automorphism belongs to $G^+$ or $sG^+$, these identifications are exhaustive. Finally, the number of nonzero entries among $\delta_y,\varepsilon_z$ is invariant under $\Aut(\g)$, it is preserved by $G^+$ and $s$ merely interchanges the two entries. This number is $0$ in \rm(H0), $1$ in \rm(H1), and $2$ in \rm(H2), so the three types are mutually non-isomorphic.
\end{proof}

\section*{Acknowledgements}
This work was partially supported by the National Natural Science Foundation of China (Grant Nos.12131012 and 12571025) and Applied Basic Research Foundation (Grant No.2025A1515011415).

\section*{Declaration of competing interest}
The authors have no competing interests to declare that are relevant to the content of this article.

\section*{Data availability}
No datasets were generated or analyzed for this study. The classification is obtained from the explicit polynomial identities and automorphism actions displayed in the paper.

\section*{Declaration of generative AI and AI-assisted technologies in the writing process}
Generative AI tools were used to assist with drafting and revising the manuscript and with preparing symbolic checks of its formulas. The authors are responsible for reviewing the mathematical arguments, the computational checks, and the final text before submission.

\end{document}